\documentclass[11pt]{article}
\usepackage[letterpaper,margin=1.25in]{geometry}
\usepackage{amsthm}
\usepackage{amssymb}
\usepackage{graphicx}
\usepackage{verbatim}
\usepackage{appendix}
\usepackage{amsmath}
\usepackage{tikz}
\usepackage{todonotes}
\usetikzlibrary{decorations.pathreplacing}

\usepackage{comment} 
\usepackage{bbm}
\usepackage{placeins}
\usepackage{amsmath}
\allowdisplaybreaks[4]

\def\R{\mathbb{R}}

\def\doubleone{ 1 \kern-.224em \hbox{\rm l}}

\newcommand\restr[2]{{
  \left.\kern-\nulldelimiterspace 
  #1 
  \littletaller 
  \right|_{#2} 
  }}

\newtheorem{remark}{Remark}
\newtheorem{theorem}{Theorem}
\newtheorem{corollary}{Corollary}
\newtheorem{lemma}{Lemma}
\newtheorem{definition}{Definition}
\title{Intrinsic Projection of Implicit Runge-Kutta Methods for semi-explicit differential-algebraic equations of index 3}

\author{Laurent O.~Jay \thanks{Department of Mathematics, 14 MacLean Hall,
        The University of Iowa, Iowa City, IA 52242-1419, USA.
        E-mail: \hbox{\tt laurent-jay@uiowa.edu}.}
	\and
	Nikita Kapur \thanks{Department of Mathematics, 14 MacLean Hall,
        The University of Iowa, Iowa City, IA 52242-1419, USA.
        E-mail: \hbox{\tt nikita-kapur@uiowa.edu}.}
	}



\begin{document}
\date{}
\maketitle

\begin{abstract}
We consider a system of semi-explicit index-3 differential-algebraic equations (DAEs) ($\dot{y}= g(y,z);\, \dot{z} = k(y,z,\lambda);\, 0 = g(y)$;\, $g_yf_zk_{\lambda}$ is non-singular) based on Runge-Kutta (RK) coefficients. For stiffly accurate RK coefficients, the standard implicit Runge-Kutta (IRK) method  gives super-convergence of the $y$-component, but not of the $z$-component. To improve the accuracy of the local error for the $z$-component, existing projected RK methods require an additional Jacobian evaluation, increasing the computational cost. In this paper, we propose a novel approach called \textit{intrinsic projection of implicit Runge-Kutta methods for index-3 DAEs (IPIRK-DAE3)} that achieves comparable accuracy without this additional evaluation while retaining the computational cost of the standard IRK method. We further analyze the reverse IPIRK-DAE3 methods. Finally, we also investigate the convergence behavior of modified Newton methods, formulated as fixed point iterations to solve the system of nonlinear equations arising from the  \textit{IPIRK-DAE3} methods.
\end{abstract}


\medskip


\pagestyle{myheadings}
\thispagestyle{plain}
\markboth{L.~O. Jay and N. Kapur}{Intrinsic Projection and Iterative Solution of Implicit Runge-Kutta Methods For Differential Algebraic Equations of Index $3$}

\section{Introduction}
  \label{Introduction}
  We consider an autonomous Hessenberg form of the semi-explicit differential-algebraic equations (DAEs) of index 3
  \begin{equation}
  {\dot y} = f(y,z) \in \R^{d_y}, \quad \dot{z} = k(y,z,\lambda) \in \R^{d_z}, \quad 0 = g(y) \in \R^{d_{\lambda}}
  \label{eqn: index 3 DAEs}
  \end{equation}
  with $y\in \R^{d_y}, \, z\in \R^{d_z}, \, \lambda\in\R^{d_{\lambda}}$ where we assume that 
  $g_y(y)f_z(y,z)k_{\lambda}(y,z,\lambda)\in\R^{d_{\lambda}\times d_{\lambda}}$ is non-singular in the neighborhood of the exact solution.
The initial values $y_0, \, z_0, \, \lambda_0$ at $t_0$ are assumed to be given and consistent, i.e., they satisfy the following consistency conditions: 
\begin{subequations}
 \begin{eqnarray}\label{eqn: consistency conditions}
    g(y_0) &\! = \!& 0,\\
   g_y(y_0)f(y_0,z_0) &\! = \!& 0, \\
   \left(g_{yy}\left( f,f \right) + g_yf_yf + g_yf_zk_{\lambda}\right)(y_0,z_0,\lambda_0) &\! = \!& 0.
   \end{eqnarray}
   \end{subequations}
  
   Standard implicit Runge-Kutta (IRK) methods applied to \eqref{eqn: index 3 DAEs} are defined as follows \cite{HaLR89, Jay94}.
   \begin{definition}\label{def: standard IRK}
       One step of an $s$-stage implicit Runge-Kutta (IRK) method with RK coefficients $a_{ij}$ for $i,j =1,\dots,s$, $b_i, \, c_i$ for $i=1,\dots,s$ applied to \eqref{eqn: index 3 DAEs} is defined as follows
    \begin{subequations}
    \label{eqn: irk IPIRK}
        \begin{eqnarray}
            Y_i &\! = \!& y_0 + h\sum_{j=1}^s a_{ij}f(Y_j,Z_j)\ \quad \mbox{for } i=1,\dots,s, \label{eqn: Yi irk  IPIRK}\\
            Z_i &\! = \!& z_0 + h\sum_{j=1}^sa_{ij}k(Y_j, Z_j, \Lambda_j) 
 \quad \mbox{for } i=1,\dots,s, \label{eqn: Zi irk  IPIRK}\\
            0 &\! = \!& g(Y_i) \quad \mbox{for } i=1,\dots,s \label{eqn: g(Yi) =0 irk IPIRK}.
        \end{eqnarray}
        The numerical solution is given by
        \begin{eqnarray}
            y_1 &\! = \!& y_0 + h\sum_{j=1}^s b_jf(Y_j,Z_j), \label{eqn: y1 irk IPIRK}\\
            z_1 &\! = \!& z_0 + h\sum_{j=1}^s b_j k(Y_j,Z_j,\Lambda_j)
            \label{eqn: z1 irk IPIRK}. 
        \end{eqnarray}
    \end{subequations}
   \end{definition}
   For {\em stiffly accurate methods}, i.e., methods satisfying $a_{si} = b_i$ for $j = 1, \ldots, s$ and $c_s = 1$, such as Radau IIA methods and Lobatto IIIC methods, we have $y_1 = Y_s$, and hence $g(y_1) = 0$. This reestablishes the super-convergence of the $y$-component but not of the $z$-component. A projection method similar to index-2 DAEs \cite{AscPet91}, \cite{Lub91}, \cite{Jay94} can be applied to improve the local error accuracy for the $z$-component such as
   \[\hat{z}_1 = z_1  + k_{\lambda}(y_1,z_1,\Lambda_s)\mu, \quad 0 = g_y(y_1)f(y_1,\hat{z}_1).\] In this paper, we explore a novel technique called intrinsic projection of implicit Runge-Kutta (IPIRK); see section~\ref{Intrinsic Projection of Implicit Runge-Kutta (IPIRK-DAE3) methods for semi-explicit index 3 DAEs} that modifies the numerical solution $z_1$ without requiring the computation of the exact Jacobian term $k_{\lambda}(y,z,\lambda)$ as needed in the projection step. Consequently, the proposed methods retain the computational cost of the standard IRK methods while avoiding the additional expense associated with the projected methods. Nevertheless, they achieve a significantly higher order of accuracy for the $z$-component than the standard IRK methods at a low additional computational cost.

   The paper is organized as  follows. In section~\ref{Intrinsic Projection of Implicit Runge-Kutta (IPIRK-DAE3) methods for semi-explicit index 3 DAEs}, we introduce the intrinsic projection of implicit Runge-Kutta (IPIRK-DAE3) methods. We analyze the existence, uniqueness, local error, and global convergence of the numerical solution for the class of IPIRK-DAE3 methods considered. In section~\ref{Reverse IPIRK_DAE3 methods}, we formulate the reverse of IPIRK-DAE3 methods using Radau I and Lobatto $IIIC^*$ coefficients. We then establish the existence, uniqueness, and local error estimate of their numerical solutions. In section~\ref{Modified Newton iterations}, we analyze the convergence behavior of modified Newton methods applied to IPIRK-DAE3 methods. In section~\ref{A numerical experiment}, we present the numerical experiments to illustrate the order results for $y$ and $z$ components. Finally, in section~\ref{Conclusion}, we summarize the main contributions of this paper.

\section{Intrinsic Projection of Implicit Runge-Kutta (IPIRK-DAE3) methods for semi-explicit index-3 DAEs}
  \label{Intrinsic Projection of Implicit Runge-Kutta (IPIRK-DAE3) methods for semi-explicit index 3 DAEs}
To improve the accuracy of the local error order of the $z$-component, it is necessary that the numerical solution $(y_1,\, z_1)$ satisfy the first hidden constraint, i.e., $g_y(y_1)f(y_1,z_1) = 0$. But this  is not true when we apply the standard IRK to the index-3 DAEs \eqref{eqn: irk IPIRK}. The main idea of IPIRK-DAE3 is to modify the numerical solution $z_1$ to $\tilde{z}_1$ as given in Definition~\ref{def:IPIRK-DAE3} so that the transformed solution $(y_1, \tilde{z}_1)$ can now enforce the extra constraint $g_y(y_1)f(y_1,\tilde{z}_1) = 0$. 

\begin{definition}
\label{def:IPIRK-DAE3} 
 Consider the numerical solution $y_1$ and $z_1$ of the standard IRK method given in definition \ref{def: standard IRK}, and define $z_1$ as
 \begin{subequations}\label{eqn: IPIRK  system}
    \begin{equation}\label{eqn: tilde-z1 IPIRK}
       \begin{aligned}
   \tilde{z}_1 &= z_0 + h\sum_{j=1}^{s-1} b_j k(Y_j,Z_j,\Lambda_j) + hb_sk(Y_s,Z_s,\bar{\Lambda}_s) \\
  &= z_1 - hb_sk(Y_s,Z_s,\Lambda_s) + hb_sk(Y_s,Z_s,\overline{\Lambda}_s) 
  \end{aligned}
  \end{equation}
  \begin{equation}\label{eqn: gyf(y_1,tilde-z_1) = 0 IPIRK}
   0 = g_y(y_1)f(y_1,\tilde{z}_1).
  \end{equation}
  \end{subequations}
where $\bar{\Lambda}_s = \Lambda_s + \Pi_s$.
\end{definition}

As an example of the IPIRK-DAE3 method, we consider the Radau IIA coefficients for $s=2$ \cite{Butcher2008}
\begin{equation*}
\begin{array}[b]{c|c}
c & A \\ \hline
  & b^T 
\end{array}
=
\begin{array}[b]{c|cc}
1/3 & 5/12 & -1/12 \\
1   & 3/4  & 1/4   \\ \hline
    & 3/4  & 1/4 
\end{array},
\label{IPIRK-DAE2 Radau IIA s=2}
\end{equation*} which leads to 
\begin{eqnarray*}
    Y_1 &\! = \!& y_0 + h\left( \frac{5}{12} f(Y_1,Z_1) - \frac{5}{12} f(Y_2,Z_2)  \right)\\
    y_1\, =\, Y_2 &\! = \!& y_0 + h \left( \frac{3}{4} f(Y_1,Z_1) + \frac{1}{4}f(Y_2,Z_2) \right)\\
    Z_1 &\! = \!& z_0 + h\left( \frac{5}{12} k(Y_1,Z_1,\Lambda_1) - \frac{5}{12} k(Y_2,Z_2,\Lambda_2)  \right)\\
    Z_2 &\! = \!1& z_0 + h \left( \frac{3}{4} k(Y_1,Z_1,\Lambda_1) + \frac{1}{4}f(Y_2,Z_2,\Lambda_2) \right)\\
    \tilde{z}_1 &\! = \!& z_0 + h\left( \frac{3}{4}k(Y_1,Z_1, \Lambda_1) + \frac{1}{4}k(Y_2,Z_2,\overline{\Lambda}_2) \right)\\
    g(Y_1) &\! = \!& 0,\\
    g(y_1)\, = \, g(Y_2) &\! = \!&  0,\\
    g_y(y_1)f(y_1,\tilde{z}_1) &\!=\!& 0.
\end{eqnarray*}

From the above application of the standard IRK methods, it is significant to observe that all the internal stages $Y_i$, for $i=1,\dots,s$, satisfy \eqref{eqn: g(Yi) =0 irk IPIRK}. For stiffly accurate methods, i.e., for $i = 1,\dots,$ $a_{si} = b_i$, we have $Y_s = y_1$, implying that the numerical solution $y_1$ satisfies the constraint $g(y) = 0$. Whereas the internal stages $Z_i$, in particular $Z_s = z_1$ \eqref{eqn: irk IPIRK},  do not satisfy such a constraint. This hinders the numerical solution $z_1$ from achieving super-convergence. However, if we modify the numerical solution by perturbing the last internal stage $\overline{\Lambda}_s = \Lambda_s + \Pi_s$, then the transformed numerical solution $\tilde{z}_1$ \eqref{eqn: tilde-z1 IPIRK} satisfies the constraint $g_y(y)f(y,z) = 0$ \eqref{eqn: gyf(y_1,tilde-z_1) = 0 IPIRK}. This guaranties an improvement in the local error order of the $z$-component. 

\noindent
We consider the RK matrix, $A := (a_{ij})_{i,j=1}^s$, to be invertible. Furthermore, we consider the well-known simplifying assumptions given as follows:

    \begin{equation}\label{eqn: simplifying assumptions}
       \begin{aligned}
        B(p): &\sum_{j=1}^s b_jc_j^{k} = \frac{1}{k} \quad \mbox{for } k=1,\dots,p, \\
        C(q): &\sum_{j=1}^s a_{ij}c_j^{k-1}   = \frac{c_i^k}{k}, \quad \mbox{for } i=1,\dots,s, \,\, k=1,\dots,q, \\
        D(r): &\sum_{i=1}^s b_ic_i^{k-1}a_{ij}  = \frac{b_j}{k}\left( 1 - c_j^k\right) \quad \mbox{for } j=1,\dots,s, \,\, k = 1,\dots, r. 
      \end{aligned}
    \end{equation}

The existence and uniqueness of the system of nonlinear equations of the IPIRK-DAE3 methods \ref{def:IPIRK-DAE3} is shown in the following theorem. 

\begin{theorem}[Existence and Uniqueness]\label{th: existence and uniqueness IPIRK}
    Let us suppose that $y_0 = y_0(h)$, $z_0 = z_0(h)$, $\lambda_0 = \lambda_0(h)$ satisfy 
    \begin{equation}\label{eqn: conditions existence and uniqueness IPIRK}
       \begin{aligned}
           g(y_0) = \mathcal{O}(h^3), \quad g_y(y_0)f(y_0, z_0) = \mathcal{O}(h^2),\\
           \left( g_{yy}(f,f) + g_yf_yf + g_yf_zk \right)(y_0,z_0, \lambda_0) = \mathcal{O}(h),
       \end{aligned} 
    \end{equation}
    and $g_y(y)f_z(y,z)k_{\lambda}(y,z,\lambda)$ is invertible in the neighborhood of $(y_0, z_0, \lambda_0)$. If the RK-matrix $A$ is invertible and $b_s \neq 0$, then for $h\leq h_
    0$ and for $i=1,2,\dots,s$, the non-linear system \ref{def:IPIRK-DAE3} possesses a locally unique solution that satisfies
    \begin{equation}\label{eqn: Y_i - y_1 = O(h), etc existence and uniqueness IPIRK}
       \begin{split}
           Y_i - y_0 = \mathcal{O}(h), \quad Z_i - z_0 = \mathcal{O}(h), \quad \Lambda_i - \lambda_0 = \mathcal{O}(h),\\
            y_1 - y_0 = \mathcal{O}(h), \quad \tilde{z}_1 - z_0 = \mathcal{O}(h), \quad \overline{\Lambda}_s - \lambda_0 = \mathcal{O}(h).
        \end{split}
    \end{equation}
\end{theorem}
\begin{remark}
 The conditions given in \eqref{eqn: conditions existence and uniqueness IPIRK} imply that the solution $(\eta, \xi, \nu)$ is close to the consistent initial values. Moreover, \ref{def:IPIRK-DAE3} implies that the solution $(Y_i, Z_i, \Lambda_i)$ does not depend on $\lambda_0$. The value of $\lambda_0$ in \eqref{eqn: conditions existence and uniqueness IPIRK} indicates that the solution branch of $\left(g_{yy}(f,f) + g_yf_yf + g_yf_zk\right)(y,z,\lambda) =0$ to which the numerical solution $\tilde{z}_1$ is close. 
\end{remark}
\begin{proof}
The proof for the existence and uniqueness of the internal stages $Y_i, \, Z_i, \, \Lambda_i$ and the numerical solution $y_1$ is inspired by \cite[Theorem VII.4.1]{HaWa96} and is discussed more precisely in \cite[Theorem 3.1]{Jay95cgs}. To show the existence and uniqueness of $\tilde{z}_1$ and $\overline{\Lambda}_s$, we use the system comprising equations \eqref{eqn: tilde-z1 IPIRK} and \eqref{eqn: gyf(y_1,tilde-z_1) = 0 IPIRK}. Consider
\begin{align}\label{eqn: 1/h^2g_yf = 0 IPIRK}
    0 &= \frac{1}{h}g_y(y_1)f(y_1,\tilde{z}_1)
\end{align} Substituting the value of $\tilde{z}_1$ from the equation \eqref{eqn: tilde-z1 IPIRK} into the equation \eqref{eqn: 1/h^2g_yf = 0 IPIRK}, we get
\begin{align}
    R(\overline{\Lambda}_s, h) &:= \frac{1}{h}g_y(y_1)f(y_1,z_0 + h\sum_{j=1}^{s-1} b_j k(Y_j,Z_j,\Lambda_j) + hb_sk(Y_s,Z_s,\bar{\Lambda}_s)) = 0.
\end{align}
Using \eqref{eqn: Y_i - y_1 = O(h), etc existence and uniqueness IPIRK}, and taking the derivative with respect to $\overline{\Lambda}_s$ at $h=0$, we obtain
\begin{align}
    DR(\overline{\Lambda}_s,h)\vert_{h=0} &= b_s g_y(y_0)f_z(y_0,z_0)k_{\lambda}(y_0,z_0\lambda_0).
\end{align}
Since $b_s \neq 0$ and $g_y(y_0)f_z(y_0,z_0)k_{\lambda}(y_0,z_0\lambda_0)$ is non-singular \eqref{eqn: index 3 DAEs}, the Jacobian $DR(\overline{\Lambda}_s,h)\vert_{h=0}$ is non-singular. Hence, from the Implicit Function Theorem, we have the desired result.  
\end{proof}

The next objective is to obtain a local error estimate for the differential variables $y_1,\, \tilde{z}_1$ compared to their exact solutions $y(t), \, z(t)$ at $t_0 + h$, passing through the consistent initial values $(y_0, z_0, \lambda_0)$ at $t_0$. It is crucial to observe the relation between $z_1$ \eqref{eqn: z1 irk IPIRK} and $\tilde{z}_1$ \eqref{eqn: tilde-z1 IPIRK}, $\tilde{z}_1 = z_1 -hb_sk(Y_s,Z_s,\Lambda_s) + hb_sk(Y_s,Z_s,\overline{\Lambda}_s)$ to understand that the tree theory for the standard IRK methods will be the same for the IPIRK method as well. Hence, in this paper, we will not discuss the tree theory again for semi-explicit index-3 DAEs which can be found in \cite{Jay94}. We will only present the following main results for the local error analysis. 

\noindent
For the local error, we obtain:

\begin{theorem}
Consider the semi-explicit system of index-3 DAEs \eqref{eqn: index 3 DAEs} with consistent initial values $(y_0, z_0, \lambda_0)$ at $t_0$, and such that $g_y(y)f_z(y,z)k_{\lambda}(y,z,\lambda)$ exists and is invertible in a neighborhood of the exact solution. Consider an IPIRK-DAE3 method \eqref{eqn: IPIRK  system} having an invertible matrix $A$, with RK coefficients satisfying the simplifying assumptions $B(p),\, C(q)$ and $D(r)$ with $q \geq 2$. Then we have
    \begin{equation}\label{eqn: local error - main IPIRK}
       \begin{split}
           y_1 - y(t_0 + h) &= \mathcal{O}(h^{\mu + 1}),\\
           \tilde{z}_1 - z(t_0 + h)  &= \mathcal{O}(h^{\nu +1}),
       \end{split}
    \end{equation}
    where $\mu = \min(p,2q-1,q+r)$ and $\nu = \min(p,2q-2,q+r)$.
\end{theorem} 
\begin{proof} The local error for the $y$-component is already discussed in \cite{Jay94} or can be obtained using the techniques of \cite[Lemma 6.3]{HaLR89}. The proof of the local error for the $z$-component is inspired by \cite[Chapter III, Theorem 4.4]{Jay94}. As mentioned above, the  numerical solution $\tilde{z}_1$ can be written as 
       \begin{equation}\label{eqn: tilde-z_1 version 2 IPIRK}
           \begin{aligned}
              \tilde{z} &= z_1 + hb_sk(y_1, z_1, \Lambda_s + \Pi_s) - hb_sk(y_1,z_1, \Lambda_s) \\
              &= z_1 + \left( \int_0^1 k_{\lambda}(y_1,z_1, \Lambda_s + \tau \Pi_s) d\tau \right)hb_s\Pi_s.
           \end{aligned}
        \end{equation}
    Let $\tilde{\delta}_{zh} : = \tilde{z}_1 - z(t_0 + h)$, $\delta_{zh} : = z_1 - z(t_0 + h)$, $\delta_{yh} = y_1 - y(t_0 + h)$, $\delta_{\lambda h} = \Lambda_s - \lambda(t_0 + h) $, and define the projections

   \begin{equation}\label{eqn: projections P_z, Q_z IPIRK}
    \begin{aligned}
        Q_z &:= \left( \int_0^1 k_{\lambda}(y,z, \lambda + \tau \Pi_s) d\tau \right)\cdot \left( \mathcal{A} \right)^{-1}g_yf_z(y,z)\\
        P_z &:= I - Q_z,
    \end{aligned}
    \end{equation}
    where $\mathcal{A} = g_yf_z(y,z) \left( \int_0^1 k_{\lambda}(y,z, \lambda + \tau \Pi_s) d\tau\right)$.
    Since $g_yf_zk_{\lambda}(y,z,\lambda)$ is non-singular near the exact solution of \eqref{eqn: index 3 DAEs}, the matrix $\mathcal{A}$ is invertible for small $\Pi_s$. To find the local error of the $z$ component, we will use the fact that $\tilde{\delta}_{zh} = P_z\tilde{\delta}_{zh} + Q_z\tilde{\delta}_{zh}$. Using the definition of $P_z$ and equation \eqref{eqn: tilde-z_1 version 2 IPIRK}, we get
   \begin{equation}\label{eqn: P_z1 tilde-e_z IPIRK}
      \begin{split}
           P_z^{1}\tilde{\delta}_{zh} =& P_z^{1} \left(\tilde{z}_1 - z(t_0 + h)\right)  =  P_z^{1} \left( \delta_{zh} + \left( \int_0^1 k_{\lambda}(y_1,z_1, \Lambda + \tau \Pi_s) d\tau \right)hb_s\Pi_s\right)\\
          =& \,P_z^{1} \delta_{zh} \\
          =& P_z(t_0 + h) 
          \delta_{z} + \,\mathcal{O}\left(\|\delta_{zh}\| \cdot \left( \|\delta_{yh}\| + \|
         \delta_{zh}\| + \|\delta_{{\lambda} h}\| \right)\right),
     \end{split}
   \end{equation}
   where  $P_z^{1}$ and $P_z(t_0 + h)$ are the projections given by \eqref{eqn: projections P_z, Q_z IPIRK} 
   evaluated at $(y_1,z_1, \Lambda_s)$  and $(y(t_0 + h),z(t_0 + h),\lambda(t_0 + h))$, respectively.
    Moreover, since $0= g_y(y_1)f(y_1,\tilde{z}_1)$ and $0 = g_y(y(t_0 + h))f(y(t_0 + h), z(t_0 + h))$, we get
   \begin{equation}
       \begin{aligned}
           0\,  =& \, g_y(y_1)f(y_1,\tilde{z}_1) - g_y(y(t_0 + h))f(y(t_0 + h), z(t_0 + h))\\
           =& \, g_y(y_1)f_z(y_1,z_1)(\tilde{z}_1 - z(t_0 + h)) +\, \mathcal{O}(\|\delta_{yh}\| + \|e_z\| \cdot \|\tilde{\delta}_{zh}\| + \|\tilde{\delta}_{zh}\|^2).
       \end{aligned}
   \end{equation}
  This implies
  \begin{equation}\label{eqn: Q_z1 tilde-e_z IPIRK}
          Q_z^{1}\tilde{\delta}_{zh} = \mathcal{O}\left(\|\delta_{yh}\| + \|\delta_{zh}\| \cdot \|\tilde{\delta}_{zh}\| + \|\tilde{\delta}_{zh})\|^2\right).
  \end{equation}
  Hence, from equations \eqref{eqn: P_z1 tilde-e_z IPIRK} and \eqref{eqn: Q_z1 tilde-e_z IPIRK}, we get
  \begin{equation}
      \begin{aligned}
          \tilde{\delta}_{zh} =& P_z^{1}\tilde{\delta}_{zh} + Q_z^{1}\tilde{\delta}_{zh} \\
            =& P_z(t_0 + h)\delta_{zh} + \mathcal{O}\left(\|\delta_{yh}\| + \|\delta_{zh}\|^2 + \|\delta_{{\lambda}h}\| \cdot \|\delta_{zh}\| + \|\delta_{zh}\| \cdot \| \tilde{\delta}_{zh}\| + \|\tilde{\delta}_{zh}\|^2\right).
      \end{aligned}
  \end{equation}
  Lastly, with the help of estimates given in \cite[Chapter III, Theorem 4.3]{Jay94} for $q = \hat{q} = Q$, $r = \hat{r} = R$, $\Lambda_s = \lambda_1$, and the projection $P_z(t_0 + h)$,  we obtain the desired result for the $z$-component.
\end{proof}

The following theorem gives the global convergence of the IPIRK-DAE3 methods.

\begin{theorem}\label{thm: global error IPIRK}
    Consider the semi-explicit system of index-3 DAEs \eqref{eqn: index 3 DAEs} with consistent initial values $(y_0, z_0, \lambda_0)$ at $t_0$, such that $g_y(y)f_z(y,z)k_{\lambda}(y,z,\lambda)$ exists and is invertible in a neighborhood of the exact solution. Consider an IPIRK-DAE3 method \ref{def:IPIRK-DAE3} having an invertible matrix $A$, with RK coefficients satisfying the simplifying assumptions $B(p),\, C(q)$ and $D(r)$ with $q \geq 2$. Then the global error satisfies
    \begin{equation}
       \begin{aligned}
           y(t_0 + h) - y_1 &= \mathcal{O}(h^{\nu }),\\
           z(t_0 + h) - \tilde{z}_1 &= \mathcal{O}(h^{\nu}),
       \end{aligned}
    \end{equation}
    where $\nu = \min(p,2q-2,q+r)$.
\end{theorem}

\begin{remark}
   If in addition, the function $k$ of \eqref{eqn: index 3 DAEs} is linear in $\lambda$, we get
   \begin{equation}\label{eqn: local error linear - main IPIRK}
       \begin{aligned}
           y(t_0 + h) - y_1 &= \mathcal{O}(h^{\min(p,2q-1,q+r)}),\\
          z(t_0 + h) - \tilde{z}_1  &= \mathcal{O}(h^{\min(p,2q-1,q+r)}).
       \end{aligned}
    \end{equation}
\end{remark}
\begin{proof}
    The proof is derived on similar lines to the one given in the proof of \cite[Chapter III, Theorem 5.1]{Jay94} with projections $P_z$ and $Q_z$ defined by \eqref{eqn: projections P_z, Q_z IPIRK}.
\end{proof}

A direct consequence of the Theorem \ref{thm: global error IPIRK} is the improvement of the order of the $z$-component for the Radau IIA and Lobatto IIIC IPIRK-DAE3 methods.

\begin{corollary}\label{cor: global error radau IIA and lobatto IIIC - IPIRK-DAE3}
Consider the semi-explicit system of index-3 DAEs \eqref{eqn: index 3 DAEs} with consistent initial values $(y_0, z_0, \lambda_0)$ at $t_0$, and such that $g_y(y)f_z(y,z)k_{\lambda}(y,z,\lambda)$ exists and is invertible in a neighborhood of the exact solution. Then the global error of the $s$-stage Radau IIA IPIRK-DAE3 satisfies
    \begin{equation}
       \begin{aligned}
           y(t_0 + h) - y_1 &= \mathcal{O}(h^{2s-2 }),\\
           z(t_0 + h) - \tilde{z}_1 &= \mathcal{O}(h^{2s-2}).
       \end{aligned}
    \end{equation}
 For the $s$-stage Lobatto IIIC IPIRK-DAE3 method, the global error satisfies  
\begin{equation}
       \begin{aligned}
            y(t_0 + h) - y_1  &= \mathcal{O}(h^{2s-4 }),\\
            z(t_0 + h) - \tilde{z}_1 &= \mathcal{O}(h^{2s-4}).
       \end{aligned}
    \end{equation}
\end{corollary}

\begin{remark}
    If in addition the function $k$ of \eqref{eqn: index 3 DAEs} is linear in $\lambda$, then the global error of the $s$-stage Radau IIA IPIRK-DAE3 satisfies
    \begin{equation}
       \begin{split}
           y(t_0 + h) - y_1 &= \mathcal{O}(h^{2s-1 }),\\
           z(t_0 + h) - \tilde{z}_1 &= \mathcal{O}(h^{2s-1}).
       \end{split}
    \end{equation}
 For the $s$-stage Lobatto IIIC IPIRK-DAE3 method, the global error satisfies  
\begin{equation}
       \begin{split}
            y(t_0 + h) - y_1  &= \mathcal{O}(h^{2s-3 }),\\
            z(t_0 + h)  - \tilde{z}_1 &= \mathcal{O}(h^{2s-3}).
       \end{split}
    \end{equation}    
\end{remark}

\begin{proof}
    The $s$-stage Radau IIA coefficients satisfy the simplifying assumptions $B(2s-1)$, $C(s)$ and $D(s-1)$. Hence, substituting $p = 2s-1$, $q = s$ and $r = s-1$ in Theorem \ref{thm: global error IPIRK} gives the desired result.

    \noindent
     The $s$-stage Lobatto IIIC coefficients satisfy the simplifying assumptions $B(2s-2)$, $C(s-1)$ and $D(s-1)$. Hence, by substituting $p = 2s-2$, $q = s-1$ and $r = s-1$ in Theorem \ref{thm: global error IPIRK}, we have the intended result.
\end{proof}

\section{Reverse IPIRK-DAE3 methods}
  \label{Reverse IPIRK_DAE3 methods}
  In this section, we will analyze the reverse of IPIRK-DAE3 methods for Radau IIA and Lobatto IIIC coefficients. We will first demonstrate the case when $s=2$.
  \[
\renewcommand{\arraystretch}{1.2} 
\begin{array}{c|cccc} 

c_1 & a_{11} & a_{12} \\
c_2 & a_{21} & a_{22} \\
\hline 
 & b_1 & b_2 
\end{array}
\]

\noindent
\textbf{Step 1}: Replacing $y_0 \leftrightarrow y_1$,  $z_0  \leftrightarrow \tilde{z}_1$, $h \leftrightarrow -h$, $Y_1 \leftrightarrow Y_1^*$, $Y_2 \leftrightarrow Y_2^*$, $Z_1 \leftrightarrow  Z_1^*$, $Z_2 \leftrightarrow Z_2^*$, $\Lambda_1 \leftrightarrow \Lambda_1^*$, $\Lambda_2 \leftrightarrow \Lambda_2^*$, and $\overline{\Lambda}_2 \leftrightarrow \overline{\Lambda}_2^*$ in the IPIRK-DAE3 system given in definition \ref{def:IPIRK-DAE3}, we obtain

           \begin{subequations}
                \begin{eqnarray}
                    Y_1^* &\!=\!& y_1 - h\left( a_{11}f(Y_1^*,Z_1^*) + a_{12}f(Y_2^*, Z_2^*) \right)\\
                    Y_2^* &\!=\!& y_1 - h\left(  a_{21}f(Y_1^*, Z_1^*) + a_{22}f(Y_2^*, Z_2^*)\right)\\
                    Z_1^* &\!=\!& \tilde{z}_1 - h \left( a_{11} k(Y_1^*,Z_1^*, \Lambda_1^*) + a_{12}k(y_2^*, Z_2^*, \Lambda_2^*) \right),\\
                    Z_2^* &\!=\!&  \tilde{z}_1 - h\left( a_{21}k(Y_1^*, Z_1^*, \Lambda_1^*) + a_{22}k(Y_2^*, Z_2^*, \Lambda_2^*) \right),\\
                    y_0 &\!=\!& y_1 - h \left( b_1f(Y_1^*,Z_1^*) + b_2f(Y_2^*,Z_2^*) \right)\\
                     z_0 &\!=\!& \tilde{z}_1 -  h \left( b_1 k(y_1^*,z_1^*, \Lambda_1^*) + b_2k(Y_2^*, Z_2^*, \overline{\Lambda}_2^*) \right),\\
                    0 &\!=\!& g(Y_1^*)\\
                    0 &\!=\!& g(Y_2^*)\\
                    0 &\!=\!& g(y_1)\\
               0 &\!=\!& g_y(y_1)f(y_1,\tilde{z}_1).
            \end{eqnarray}
            \end{subequations}

          \noindent  
          \textbf{Step 2}: Defining $Q_1 := Y_2^*$, $Q_2 := Y_1^*$, $P_1 := Z_2^*$, $P_2 := Z_1^*$, $U_1 := \Lambda_2^*$,   $U_2:= \Lambda_1^*$, $\overline{U}_1 := \overline{\Lambda}_2^*$, $q_1 : = y_1$, and $p_1 := \tilde{z}_1$, the above system becomes
    \begin{subequations}
       \begin{align}
           Q_1 &= q_1 - h\left( a_{22}f(Q_1,P_1) + a_{21}f(Q_2,P_2)\right), \label{eqn: Q1 step 2 reverse IPIRK}\\
           Q_2 &= q_1 - h\left( a_{12}f(Q_1,P_1) + a_{11}f(Q_2,P_2) \right), \label{eqn: Q2 step 2 reverse IPIRK}\\
            P_1 &=  p_1- h\left( a_{22}k(Q_1, P_1, U_1) + a_{21}k(Q_2, P_2, U_2) \right),\label{eqn: P1 step 2 - reverse IPIRK}\\
            P_2 &= p_1 - h \left( a_{12}k(Q_1, P_1, U_1)  + a_{11} k(Q_2,P_2, U_2)  \right), \label{eqn: P2 step 2 - reverse IPIRK}\\
            q_1 &= y_0 + h\left( b_2 f(Q_1,P_1) + b_1 f(Q_2,P_2) \right), \label{eqn: q1 step 2 reverse IPIRK}\\
            p_1 &= z_0 + h \left( b_2k(Q_1, P_1, \overline{U}_1) + b_1 k(Q_2, P_2, U_2) \right), \label{eqn: p1 step 2 reverse IPIRK}\\
              0 &= g(Q_1),\\
              0 &= g(Q_2),\\
              0 &= g(q_1)\\
              0 &= g_y(p_1)f(p_1, q_1).   
       \end{align}
    \end{subequations}  

    \noindent
     \textbf{Step 3}: Substitute the value of $q_1$ from equation \eqref{eqn: q1 step 2 reverse IPIRK} into equations \eqref{eqn: Q1 step 2 reverse IPIRK} and \eqref{eqn: Q2 step 2 reverse IPIRK}, and substitute the value of $p_1$ from \eqref{eqn: p1 step 2 reverse IPIRK} into equations \eqref{eqn: P1 step 2 - reverse IPIRK} and \eqref{eqn: P2 step 2 - reverse IPIRK} to obtain the following system
   \begin{subequations}\label{eqn: reverse radau iia-lobatto third step first estimate reverse IPIRK}
      \begin{align}
          Q_1 &= y_0 + h\left( \left(b_2 - a_{22}\right)f(Q_1,P_1) + \left( b_1 - a_{21} \right) f(Q_2,P_2)\right), \label{eqn: Q1 reverse radau iia-lobatto}\\
          Q_2 &= y_0 + h\left(  \left( b_2 - a_{12} \right)f(Q_1,P_1) + \left( b_1 - a_{11}\right)f(Q_2,P_2) \right), \label{eqn: Q2 reverse radau iia-lobatto}\\
          P_1 &= z_0 + h\left( b_2k(Q_1,P_1,\overline{U}_1) -  a_{22}k(Q_1,P_1, U_1) + \left( b_1 - a_{21}\right)k(Q_2,P_2,U_2) \right),\\
            P_2 &= z_0 + h\left( b_2k(Q_1, P_1, \overline{U}_1) -  a_{12}k(Q_1, P_1, U_1) + \left( b_1 - a_{11} \right)k(Q_2, P_2, U_2) \right),\\
           q_1 &= y_0 + h\left( b_2 f(Q_1,P_1) + b_1 f(Q_2,P_2) \right), \\
           p_1 &= z_0 + h \left( b_2k(Q_1, P_1, \overline{U}_1) + b_1 k(Q_2, P_2, U_2) \right), \\
          0 &= g(Q_1),\\
          0 &= g(Q_2),\\
          0 &= g(q_1)\\
          0 &= g_y(p_1)f(p_1, q_1). 
      \end{align}
   \end{subequations}
   Using the reverse coefficients $a_{ij^*} = b_{s+1-j} - a_{s_1-i,s+1}$, $b_i^* = b_{s+1-i}$, $c_i^* = 1- c_{s+1-i}$, and since Radau IIA and Lobatto IIIC are stiffly accurate coefficients, then $a_{21} = b_1$ and $a_{22} = b_2$. This implies that $a_{11}^* = b_2 - a_{22} = 0$ and $a_{12}^* = b_1 - a_{21} = 0$. Then the system \eqref{eqn: reverse radau iia-lobatto third step first estimate reverse IPIRK} becomes

        \begin{align*}
           Q_1 &= y_0,\\
        Q_2 &= y_0 + h \left( a_{21}^* f(Q_1,P_1) +  a_{22}^* f(Q_2, P_2)\right),\\
         P_1 &= z_0 + h \left( b_1^* k(Q_1, P_1,\overline{U}_1) + \left(- b_1^*  \right) k(Q_1,P_1,U_1) \right),\\
       P_2 &= z_0 + h \left(  b_1^* k(Q_1,P_1, \overline{U}_1) + \left( a_{21}^* - b_1^*  \right)k(Q_1,P_1,U_1) + a_{22}^*k(Q_2,P_2,U_2)\right), \\
        q_1 &= y_0 + h\left( b_1^* f(Q_1,P_1) + b_2^* f(Q_2,P_2) \right),\\
         p_1 &= z_0 + h \left( b_1^*k(Q_1,P_1,\overline{U}_1) + b_2^* k(Q_2,P_2,U_2) \right),\\
        0 &= g(Q_1),\\
        0 &= g(Q_2),\\
        0 &= g(q_1)\\
        0 &= g_y(q_1)f(q_1,p_1).
      \end{align*}

Similarly, following these steps, for $i = 2,\dots,s$ we obtain the following reverse IPIRK-DAE3 method for general $s$: 
\begin{subequations}\label{eqn: reverse IPIRK system}
  \begin{align}
        Q_1 &= y_0,\\
        Q_i &= y_0 +  h\sum_{j=1}^{s} a_{ij}^*  f(Q_j,P_j),\\
         P_1 &= z_0 + h\left( b_1^* k(Q_1, P_1, \overline{U}_1)  + \left( -b_1^*\right) k(Q_1,P_1,U_1) \right),\\
        P_i &= z_0 + h\left( b_1^* k(Q_1,P_1, \overline{U}_1) + \left( a_{i1}^* - b_1^* \right)k(Q_1,P_1,U_1) + \sum_{j=2}^{s} a_{ij}^* k(Q_j,P_j, U_j)  \right),\\
        q_1 &= y_0 + h\sum_{j=1}^s b_j^* f(Q_j, P_j), \\
        p_1 &= z_0 + h \left( b_1^* k(Q_1,P_1, \overline{U}_1) + \sum_{j=2}^s b_j^* k(Q_j, P_j, U_j) \right),\\
        0 &= g(Q_i) \quad \text{for } i = 1, \dots, s, \\
        0 &= g(q_1),\\
        0 &= g_y(q_1)f(q_1,p_1),  
    \end{align}
  \end{subequations} 

    where $a_{1j}^* = b_s-j - a_{s, s-j} = 0$ since Radau IIA and Lobatto $IIIC$ are stiffly accurate methods. Moreover, since the initial values $(y_0,z_0,\lambda_0)$ are consistent \eqref{eqn: index 3 DAEs}, we do not include $g(y_0) = 0$ and $g_y(y_0)f(y_0,z_0) = 0$ when
    defining the above system for the reverse IPIRK-DAE3 methods. Observe that the reverse of the Radau IIA and Lobatto IIIC coefficients are the Radau I and Lobatto $IIIC^*$ coefficients, respectively. Since these coefficients do not share the same properties, the existence and uniqueness of the reverse IPIRK-DAE3 methods \eqref{eqn: reverse IPIRK system} are established separately for each set of coefficients. 
  
  \subsection{Reverse IPIRK-DAE3 with Lobatto $IIIC^*$ Coefficients} 
  Lobatto $IIIC^*$ coefficients satisfy the property that when $a_{is}^* = b_{1} - a_{s+1-i,1} = 0$, for $i = 1,\dots,s$, the reverse IPIRK-DAE3 system \eqref{eqn: reverse IPIRK system} is as follows:

\begin{subequations}\label{eqn: Lobatto IIIC* system reverse IPIRK}
 \begin{align}
        Q_1 &= y_0,\\
        Q_i &= y_0 +  h\sum_{j=1}^{s-1} a_{ij}^*  f(Q_j,P_j), \, i = 2, \dots, s,\\
         P_1 &= z_0 + h\left( b_1^* k(Q_1, P_1, \overline{U}_1)  + \left( -b_1^*\right) k(Q_1,P_1,U_1) \right), \\
        P_i &= z_0 + h\left( b_1^* k(Q_1,P_1, \overline{U}_1) + \left( a_{i1}^* - b_1^* \right)k(Q_1,P_1,U_1) + \sum_{j=2}^{s-1} a_{ij}^* k(Q_j,P_j, U_j)  \right), \, i = 2,\dots,s\\
        q_1 &= y_0 + h\sum_{j=1}^s b_j^* f(Q_j, P_j), \\
        p_1 &= z_0 + h \left( b_1^* k(Q_1,P_1, \overline{U}_1) + \sum_{j=2}^s b_j^* k(Q_j, P_j, U_j) \right),\\
        0 &= g(Q_i) \quad \text{for } i = 1, \dots, s, \\
        0 &= g(q_1),\\
        0 &= g_y(q_1)f(q_1,p_1).   
    \end{align}
\end{subequations}

To establish the existence and uniqueness of the above system \eqref{eqn: Lobatto IIIC* system reverse IPIRK}, we will first define the following matrices
\begin{subequations}\label{eqn: matricies M_1l and M_2l Lobatto IIIC*}
\begin{align}\label{eqn: M_1l matrix}
    \mathcal{M}_{1L} &:= \begin{bmatrix}
                            a_{21}^* && a_{22}^* && \dots && a_{2,s-1}^* && 0\\
                        a_{31}^* && a_{32}^* &&\dots && a_{3,s-1}^* &&  0\\
                        \vdots && \vdots && \dots && \vdots && \vdots\\
                        a_{s1}^* && a_{s2}^* && \dots && a_{s,s-1}^* && 0\\
                        b_1^* && b_2^* && \dots && b_{s-1}^* && b_s^*
                         \end{bmatrix},
\end{align}
and 
\begin{align}\label{eqn: M_2L matrix}
    \mathcal{M}_{2L}  &:= \begin{bmatrix}
                   b_1^* && -b_1^* && 0 && \dots && 0\\
                   b_1^* && a_{21}^* - b_1^* && a_{22}^* && \dots && a_{2,s-1}^*\\
                   \vdots && \vdots && \vdots && \dots && \vdots\\
                   b_1^* && a_{s1}^* - b_1^* && a_{s2}^* && \dots && a_{s,s-1}^*
                \end{bmatrix},
\end{align}
\end{subequations}
and show that they are non-singular.

\begin{lemma}\label{lem: M_1L is non-singular}
    For $i,j = 1, \dots, s$, let $a_{ij}^*$, $b_i^*$, $c_i^*$ denote the Lobatto $IIIC^*$ coefficients with $b_s^* \neq 0$, and suppose that the matrix \[\mathcal{A}^*:= \begin{bmatrix}
                            a_{21}^* && a_{22}^* && \dots && a_{2,s-1}^*\\
                        a_{31}^* && a_{32}^* &&\dots &&  a_{3,s-1}^*\\
                        \vdots && \vdots && \dots && \vdots\\
                        a_{s1}^* && a_{s2}^* && \dots && a_{s,s-1}^*
                         \end{bmatrix}\] is non-singular. Then the matrix $\mathcal{M}_{1L}$ defined by \eqref{eqn: M_1l matrix} is non-singular. 
\end{lemma}
\begin{proof}
     Using the hypothesis, we can observe that  $\det(\mathcal{M}_{1L}) = (-1)^{2s}b_s^* \det(\mathcal{A}^*) \neq 0$. Hence, the matrix $\mathcal{M}_{1L}$ is non-singular.
\end{proof}

\begin{lemma}\label{lem: M_2L is non-singular}
For $i,j = 1, \dots, s$, let $a_{ij}^*$, $b_i^*$, $c_i^*$ denote the Lobatto $IIIC^*$ coefficients with $b_1^* \neq 0$, and suppose that the matrix
\[\mathcal{A}^*:= \begin{bmatrix}
                            a_{21}^* && a_{22}^* && \dots && a_{2,s-1}^*\\
                        a_{31}^* && a_{32}^* &&\dots &&  a_{3,s-1}^*\\
                        \vdots && \vdots && \dots && \vdots\\
                        a_{s1}^* && a_{s2}^* && \dots && a_{s,s-1}^*
                         \end{bmatrix}\] is non-singular. Then the matrix $\mathcal{M}_{2L}$ defined by \eqref{eqn: M_2L matrix} is non-singular.    
\end{lemma}
\begin{proof}
    Let us first consider the matrix
    \begin{align}\label{eqn: overline-M_1l -lobatto IIIC - reverse IPIRK}
         \overline{\mathcal{M}}_{2L} := \begin{bmatrix}
                                    b_1^* && 0 && 0 && \dots && 0 \\
                   b_1^* && a_{21}^* && a_{22}^* && \dots && a_{2,s-1}^*\\
                   \vdots && \vdots && \vdots && \dots && \vdots\\
                   b_1^* && a_{s1}^*  && a_{s2}^* && \dots && a_{s,s-1}^*
                               \end{bmatrix}.   
    \end{align} Since $b_1^* \neq 0$ and the matrix $\mathcal{A}^*$ is non-singular, it follows that $\det(\overline{\mathcal{M}}_{2L}) = b_1^* \cdot\det(\mathcal{A}^*) \neq 0$, and hence $\overline{\mathcal{M}}_{2L}$ is non-singular. Moreover, if we subtract the first two columns of $\overline{\mathcal{M}}_{2L}$, we get the matrix $\mathcal{M}_{2L}$. Now, since $\overline{\mathcal{M}}_{2L}$ is non-singular, that is, its determinant is nonzero, and we just  subtracted the two columns to get $\mathcal{M}_{1L}$, its determinant remains unchanged, that is, $\det{\mathcal{M}_{2L}} \neq  0$. Hence, $\mathcal{M}_{2L}$ is a non-singular matrix. This concludes the lemma. 
\end{proof}

\begin{remark}
    In general, for Lobatto $IIIC^*$ coefficients, the matrix $\mathcal{A}^*$ defined in Lemmas \ref{lem: M_1L is non-singular} and \ref{lem: M_2L is non-singular} is non-singular.
\end{remark}

For a given $\overline{U}_1, U_1, \dots, U_{s-1}$, the Jacobian of the internal stage equations \eqref{eqn: Lobatto IIIC* system reverse IPIRK}, written in residual form, with respect to $Q_2, \dots, Q_s, P_1, \dots, P_s$ reduces to the identity matrix at $h=0$. Hence, by the Implicit Function Theorem, the internal stage variables are locally uniquely determined and depend on $\overline{U}_1, U_1, \dots, U_{s-1}$ and $h$ in a neighborhood of the consistent initial values.

\begin{theorem}\label{thm: existsence and uniqueness of Y^*, Z^*, y_1^* Lobatto IIIC*}
    Let us suppose that the hypotheses of Lemma \ref{lem: M_1L is non-singular} and Lemma \ref{lem: M_2L is non-singular} hold. Then there exists $h_0 > 0$ such that for every $0< h \leq h_0$, the equations $G(Q_i) = 0$, $i = 2,\dots,s$, and $g(q_1) = 0$ admit a locally unique solution $(\overline{U}_1, U_1, \dots, U_{s-1})$ in the neighborhood of $(\lambda_0, \lambda_0, \dots, \lambda_0)$. 
\end{theorem}
\begin{proof}
   We prove the result by first defining the system
    \begin{align}\label{eqn: Lobatto IIIC* g-system - reverse IPIRK method}
        \begin{bmatrix}
            \frac{1}{h^2} g(Q_2)\\
            \vdots\\
            \frac{1}{h^2} g(Q_s)\\
            \frac{1}{h^2} g(q_1)
        \end{bmatrix} = \begin{bmatrix}
            0\\ \vdots \\ 0 \\0
        \end{bmatrix}.
    \end{align}
Substituting the values of $Q_2,\dots,Q_s$ and $q_1$ from \eqref{eqn: Lobatto IIIC* system reverse IPIRK} into \eqref{eqn: Lobatto IIIC* g-system - reverse IPIRK method} and defining the following, we get

    \begin{align}\label{eqn: R value 1 reverse Lobatto IIIC* - reverse IPIRK}
        R(h, Q_2,\dots,Q_s,P_1, \dots, P_s,\overline{U}_1, U_1, \dots, U_{s-1}) =  
        \begin{bmatrix}
            \frac{1}{h^2}g(y_0 +  h\sum_{j=1}^{s-1} a_{2j}^*  f(Q_j,P_j))\\
            \vdots\\
           \frac{1}{h^2}g(y_0 +  h\sum_{j=1}^{s-1} a_{sj}^*  f(Q_j,P_j))\\
           \frac{1}{h^2}g(y_0 + h\sum_{j=1}^s b_j^* f(Q_j, P_j))
        \end{bmatrix}.
    \end{align}
    Substituting the values $Q_1, P_1, \dots,P_s$ from equation \eqref{eqn: Lobatto IIIC* system reverse IPIRK} into the equation \eqref{eqn: R value 1 reverse Lobatto IIIC* - reverse IPIRK} and taking the Jacobian with respect to $(\overline{U}_1, U_1, U_2, \dots, U_{s-1})$ at $h =0$, we obtain
    \begin{align}\label{eqn: DR value Lobatto IIIC* - reverse IPIRK}
        DR(Q_2, \dots, Q_s, P_1, \dots, P_s, \overline{U}_1,U_1,\dots,U_{s-1})\vert_{h=0} &= \mathcal{M}_{1L} \cdot \mathcal{M}_{2L} \otimes g_yf_zk_{\lambda}(y_0,z_0, \lambda_0),
\end{align}
    where the matrices $\mathcal{M}_{1L}$ and $\mathcal{M}_{2L}$ are given by \eqref{eqn: matricies M_1l and M_2l Lobatto IIIC*}. From Lemma \ref{lem: M_1L is non-singular} and Lemma \ref{lem: M_2L is non-singular}, and using the fact that $g_y(y_0)f_z(y_0,z_0)k_{\lambda}(y_0,z_0,\lambda_0)$ is non-singular \eqref{eqn: index 3 DAEs}, we can conclude that the Jacobian \[DR(Q_2, \dots, Q_s, P_1, \dots, P_s, \overline{U}_1,U_1,\dots,U_{s-1})\vert_{h=0}\] is non-singular. Hence, by applying the Implicit Function Theorem, we have the desired result.
\end{proof}

\begin{theorem}\label{thm: Existence and uniqueness of tilde-z_1* Lobatto IIIC*}
     Assume that $b_s^* \neq 0$. Then there exists $h_0 > 0$ such that for every $0< h \leq h_0$, the hidden constraint equation \[g_y(q_1)f(q_1, p_1) = 0\] possesses a unique solution $U_s$ in the neighborhood of the consistent initial value $\lambda_0$. 
\end{theorem}
\begin{proof}
    We begin the proof by defining
    \begin{align}\label{eqn: tilde-R first value reverse lobattoIIIC - reverse IPIRK}
       \tilde{R}(h,U_s) : = \frac{1}{h}g_y(q_1)f(q_1,p_1).  
    \end{align}
    Substituting the value of $p_1$ from \eqref{eqn: Lobatto IIIC* system reverse IPIRK} into \eqref{eqn: tilde-R first value reverse lobattoIIIC - reverse IPIRK}, we have
    \begin{equation}\label{eqn: tilde-R second value reverse Loabtto IIIC - reverseIPIRK}
    \begin{aligned}
       \tilde{R}(h,U_s) &= \frac{1}{h}g_y(q_1)f(q_1, z_0 + h ( b_1^* k(Q_1,P_1, \overline{U}_1) + \sum_{j=2}^s b_j^* k(Q_j, P_j, U_j) )).
     \end{aligned}
    \end{equation}
    Taking the Jacobian of $\tilde{R}(h,U_s)$ with respect to $U_s$ at $h = 0$, we have
    \begin{align}
       D\tilde{R}(h,U_s)\vert_{h=0} = b_s^* g_y(y_0)f_z(y_0,z_0)k_{\lambda}(y_0,z_0,\lambda_0).
    \end{align}
    Since $b_s^* \neq 0$ and the matrix $g_yf_zk_{\lambda}(y_0,z_0,\lambda_0)$ is non-singular, the Jacobian $D\tilde{R}(h, U_s)\vert_{h=0}$ is non-singular. Hence, by applying the implicit function theorem, we conclude the result.
\end{proof}

\begin{corollary}
    Suppose that the hypotheses of Theorems \ref{thm: existsence and uniqueness of Y^*, Z^*, y_1^* Lobatto IIIC*} and \ref{thm: Existence and uniqueness of tilde-z_1* Lobatto IIIC*} hold. Then there exists $h_0 >0$, such that for every $0<h<h_0$, the reverse IPIRK-DAE3 method with Lobatto $IIIC^*$ defined by \eqref{eqn: Lobatto IIIC* system reverse IPIRK} admits a locally unique solution in a neighborhood of consistent initial values.
\end{corollary}
\begin{proof}
    The result follows immediately from the local existence and uniqueness of internal stages and Theorems \ref{thm: existsence and uniqueness of Y^*, Z^*, y_1^* Lobatto IIIC*} and \ref{thm: Existence and uniqueness of tilde-z_1* Lobatto IIIC*}.
\end{proof}

\begin{remark}
  Observe that for $s=2$, since $C(2)$ does not hold, we consider linearity in $k(y,z,\lambda)$. 
\end{remark}

Next, we discuss the existence and uniqueness of the reverse IPIRK-DAE3 methods with Radau I coefficients.

\subsection{Reverse IPIRK-DAE3 method with Radau I Coefficients} For Radau I coefficients, the system given by \eqref{eqn: reverse IPIRK system} remains the same and is presented as follows:
\begin{subequations}\label{eqn: Radau I system reverse IPIRK}
  \begin{align}
        Q_1 &= y_0,\\
        Q_i &= y_0 +  h\sum_{j=1}^{s} a_{ij}^*  f(Q_j,P_j), \,  i = 2, \dots , s, \\
         P_1 &= z_0 + h\left( b_1^* k(Q_1, P_1, \overline{U}_1)  + \left( -b_1^*\right) k(Q_1,P_1,U_1) \right),\\
        P_i &= z_0 + h\left( b_1^* k(Q_1,P_1, \overline{U}_1) + \left( a_{i1}^* - b_1^* \right)k(Q_1,P_1,U_1) + \sum_{j=2}^{s} a_{ij}^* k(Q_j,P_j, U_j)  \right), \,i=2,\dots,s \\
        q_1 &= y_0 + h\sum_{j=1}^s b_j^* f(Q_j, P_j), \\
        p_1 &= z_0 + h \left( b_1^* k(Q_1,P_1, \overline{U}_1) + \sum_{j=2}^s b_j^* k(Q_j, P_j, U_j) \right),\\
        0 &= g(Q_i) \quad \text{for } i = 1, \dots, s, \\
        0 &= g(q_1),\\
        0 &= g_y(q_1)f(q_1,p_1),  
    \end{align}
  \end{subequations} 
To prove the existence and uniqueness, we introduce the following matrices $\mathcal{M}_{1R}$ and $\mathcal{M}_{2R}$ and establish their non-singularity. 
\begin{subequations}\label{eqn: M_1R and M_2R matrices Radau I reverse IPIRK}
\begin{align}
    \mathcal{M}_{1R} &:= \begin{bmatrix}
           a_{21}^* && a_{22}^* && \dots && a_{2,s}^*\\
           a_{31}^* && a_{32}^* &&\dots &&  a_{3,s}^*\\
           \vdots && \vdots && \dots && \vdots\\
           a_{s1}^* && a_{s2}^* && \dots && a_{s,s}^*\\
                        b_1^* && b_2^* && \dots && b_s^*
\end{bmatrix}\\
\mathcal{M}_{2R} &:= \begin{bmatrix}
                   b_1^* && -b_1^* && 0 && \dots && 0\\
                   b_1^* && a_{21}^* - b_1^* && a_{22}^* &&\dots && a_{2,s-1}^*\\
                   \vdots && \vdots && \vdots && \dots && \vdots\\
                   b_1^* && a_{s1}^* - b_1^* && a_{s2}^* && \dots && a_{s,s-1}^* 
                 \end{bmatrix}.
\end{align} 
\end{subequations} 

  Observe that since the matrix $\mathcal{M}_{2R}$ is the same as the matrix $\mathcal{M}_{2L}$ \eqref{eqn: M_2L matrix}, it is non-singular. Hence, we will show the non-singularity of the matrix $\mathcal{M}_{1R}$ in the next lemma.

\begin{lemma}\label{lem: M_1R non-singular Radau I - reverse IPIRK}
For $i,j = 1,\dots,s$, let $a_{ij}^*$, $b_i^*$, $c_i^*$ denote the Radau I coefficients satisfying $C(s)$, $B(2s-1)$, 
and $D(s-1)$ simplifying assumptions \eqref{eqn: simplifying assumptions}. Then the matrix given by $\mathcal{M}_{1R}$ \eqref{eqn: M_1R and M_2R matrices Radau I reverse IPIRK} is non-singular.
\end{lemma}
\begin{proof}
    Consider a Vandermonde-type matrix,
    \begin{align}
        V := \begin{bmatrix}
                1 & 1 & \dots & 1\\
                2c_1^* & 2c_2^* & \dots & 2c_s^*\\
                 3(c_1^*)^2 & 3(c_2^*)^2 & \dots & 3(c_s^*)^2\\
                \vdots & \vdots & \dots & \vdots\\
                s(c_1^*)^{s-1} & s(c_2^*)^{s-1} & \dots & s(c_s^*)^{s-1}
             \end{bmatrix}.
    \end{align} Observe that $\det(V) = s!\det(\tilde{V})$, where \[\tilde{V} := \begin{bmatrix} 1 & 1 & \dots & 1\\ c_1^* & c_2^* & \dots & c_s^*\\ \vdots & \vdots & \dots & \vdots\\
    c(_1^*)^{s-1} & (c_2^*)^{s-1} & \dots & (c_s^*)^{s-1}
    \end{bmatrix}.\] Since the $c_i^*$ are distinct, $\tilde{V}$ is a Vandermonde-type and is therefore non-singular. Next, consider

\begin{align*}
        V\mathcal{M}_{1R}^T &= \begin{bmatrix}
                      \sum_{j=1}^sa_{2j}^* &  \dots & \sum_{j=1}^s a_{sj}^* & \sum{j=1}^s b_j^*\\
                     2 \sum_{j=1}^sa_{2j}^*c_j^* &  \dots & 2\sum_{j=1}^s a_{sj}^*c_j^* & 2\sum{j=1}^s b_j^*c_j^*\\
                     \vdots &  \dots & \vdots & \vdots\\
                     s\sum_{j=1}^sa_{2j}^*(c_j^*)^{s-1} & \dots & s\sum_{j=1}^s a_{sj}^*(c_j^*)^{s-1} & s\sum{j=1}^s b_j^*(c_j^*)^{s-1}
                  \end{bmatrix}
\end{align*}
Using $B(2s-1)$ and $C(s)$ conditions, the matrix $V\mathcal{M}_{1R}$ becomes
 \begin{align}                
    V\mathcal{M}_{1R}^T &= \begin{bmatrix}
                        c_2^* & c_3^* & \dots & c_s^* & 1\\
                        (c_2^*)^2 & (c_3^*)^2 & \dots & (c_s^*)^2 & 1\\
                        \vdots & \vdots & \dots & \vdots & \vdots\\
                        (c_2^*)^s & (c_3^*)^s & \dots & (c_s^*)^s & 1\\
                     \end{bmatrix}.
    \end{align} Since $c_i^*$ are distinct, $ V\mathcal{M}_{1R}^T$ is a non-singular Vandermonde-type matrix. As $V\mathcal{M}_{1R}^T$ and $V$ are non-singular, this implies that the matrix $\mathcal{M}_{1R}^T$ is non-singular. Lastly, given that the transpose of a non-singular matrix is non-singular, we can conclude that $\mathcal{M}_{1R}$ is non-singular.    
\end{proof}

\begin{lemma}\label{lem: M_2L Radau I - reverse IPIRK}
    For $i,j = 1, \dots, s$, let $a_{ij}^*$, $b_i^*$, $c_i^*$ denote the Radau I coefficients with $b_1^*\neq 0$, and suppose that the matrix 
    \[\mathcal{A}^*:= \begin{bmatrix}
                            a_{21}^* && a_{22}^* && \dots && a_{2,s-1}^*\\
                        a_{31}^* && a_{32}^* &&\dots &&  a_{3,s-1}^*\\
                        \vdots && \vdots && \dots && \vdots\\
                        a_{s1}^* && a_{s2}^* && \dots && a_{s,s-1}^*
                         \end{bmatrix}\] is non-singular. Then the matrix $\mathcal{M}_{2R}$ defined by \eqref{eqn: M_1R and M_2R matrices Radau I reverse IPIRK} is non-singular.    
\end{lemma}

\begin{proof}
    The proof is analogous to that given in Lemma \eqref{lem: M_2L is non-singular}, and hence, we skip the details.
\end{proof}

For a given $\overline{U}_1, U_1, \dots, U_{s}$, the Jacobian of the internal stage equations \eqref{eqn: Radau I system reverse IPIRK}, written in residual form, with respect to $Q_2, \dots, Q_s, P_1, \dots, P_s$ reduces to the identity matrix at $h=0$. Hence, by the Implicit Function Theorem, the internal stage variables are locally uniquely determined and depend smoothly on $\overline{U}_1, U_1, \dots, U_{s}$ and $h$ in a neighborhood of the consistent initial values.

\begin{theorem}\label{thm: existsence and uniqueness of Y^*, Z^*, y_1^* Radau I}
    Let us suppose that the hypotheses of Lemma \ref{lem: M_1R non-singular Radau I - reverse IPIRK} and Lemma \ref{lem: M_2L Radau I - reverse IPIRK} hold. Then there exists $h_0 > 0$ such that for every $0< h \leq h_0$, the equations $G(Q_i) = 0$ for $i=1,\dots,s$ and $g(q_1) = 0$ admit a locally unique solution $(\overline{U}_1, U_1, \dots, U_{s-1})$ in the neighborhood of $(\lambda_0,\lambda_0,\dots, \lambda_0)$. 
\end{theorem}
\begin{proof}
    The proof follows the same steps as that of Theorem \ref{thm: existsence and uniqueness of Y^*, Z^*, y_1^* Lobatto IIIC*} up to equation \eqref{eqn: R value 1 reverse Lobatto IIIC* - reverse IPIRK}. We therefore present the remainder of the proof. Taking the Jacobian of  \eqref{eqn: R value 1 reverse Lobatto IIIC* - reverse IPIRK} with respect to $\overline{U}_1, U_1, U_2, \dots, U_{s-1}$ at $h =0$, we obtain
    \begin{align}\label{eqn: DR value Lobatto IIIC* - reverse IPIRK}
        DR(Q_2, \dots, Q_s, P_1, \dots, P_s, \overline{U}_1,U_1,\dots,U_{s-1})\vert_{h=0} &= \mathcal{M}_{1R} \cdot \mathcal{M}_{2R} \otimes g_yf_zk_{\lambda}(y_0,z_0, \lambda_0),
\end{align}
where the matrices $\mathcal{M}_{1R}$ and $\mathcal{M}_{2R}$ are given by \eqref{eqn: M_1R and M_2R matrices Radau I reverse IPIRK}. By Lemma \ref{lem: M_1R non-singular Radau I - reverse IPIRK} and Lemma \ref{lem: M_2L Radau I - reverse IPIRK}, together with the non-singularity of $g_y(y_0)f_z(y_0,z_0)k_{\lambda}(y_0,z_0,\lambda_0)$ in \eqref{eqn: index 3 DAEs}, we conclude that the Jacobian $DR(Q_2, \dots, Q_s, P_1, \dots, P_s, \overline{U}_1,U_1,\dots,U_{s-1})\vert_{h=0}$ is non-singular. Hence, by applying the Implicit Function Theorem, we have the desired result. 
\end{proof}

\begin{theorem}\label{thm: Existence and uniqueness thm 2 Radau I - reverse IPIRK}
    Assume that $b_s^* \neq 0$. Then there exists $h_0 > 0$ such that for every $0< h \leq h_0$, the hidden constraint equation \[g_y(q_1)f(q_1, p_1) = 0\] possesses a unique solution $U_s$ in the neighborhood of a consistent initial value $\lambda_0$. 
\end{theorem}
\begin{proof}
    The proof follows the same steps as that of Theorem \ref{thm: Existence and uniqueness of tilde-z_1* Lobatto IIIC*}. We therefore skip the detail.
\end{proof}

\begin{corollary}
    Suppose that the hypotheses of Theorems \ref{thm: existsence and uniqueness of Y^*, Z^*, y_1^* Radau I} and \ref{thm: Existence and uniqueness thm 2 Radau I - reverse IPIRK} hold. Then there exists $h_0 >0$, such that for every $0<h<h_0$, the reverse IPIRK-DAE3 method with Radau I defined by \eqref{eqn: Radau I system reverse IPIRK} admits a locally unique solution in a neighborhood of consistent initial values.
\end{corollary}
\begin{proof}
    The result follows immediately from the local existence and uniqueness of internal stages and Theorems \ref{thm: existsence and uniqueness of Y^*, Z^*, y_1^* Radau I} and \ref{thm: Existence and uniqueness thm 2 Radau I - reverse IPIRK}.
\end{proof}

After establishing the existence and uniqueness of the reverse IPIRK-DAE3 methods using Lobatto $IIIC^*$ and Radau I coefficients, we will now determine the local error of the reverse method.

\subsection{Local Error Analysis}
 We derive the local error bounds for the reverse IPIRK-DAE3 methods with Lobatto $IIIC^*$ and Radau I coefficients simultaneously. Since the reverse method with Lobatto $IIIC^*$ coefficients differs from that with Radau I coefficients only through an additional condition $a_{is}^* = 0$ for $i = 1,\dots,s$, which does not affect the local error analysis, it suffices to consider the general form of the method in \eqref{eqn: reverse IPIRK system}.

 The asymptotic expansion of the local error for ordinary differential equations \cite{HaNW93} is extended to obtain the asymptotic expansions of the local error for $y$ and $z$ components \eqref{eqn: local error - main IPIRK} of the IPIRK-DAE3 method \ref{def:IPIRK-DAE3}.
 \begin{subequations}\label{eqn: local error expansion IPIRK}
        \begin{align}\label{eqn: y(t+h) local exapnsion IPIRK}
           y(t + h) - \psi_y(y(t),z(t),\lambda(t),h) &= h^{\mu + 1}e_{y,\mu + 1}(t) + \mathcal{O}(h^{\mu + 1})\\
           z(t + h) - \psi_z(y(t),z(t),\lambda(t),h) &= h^{\nu + 1}e_{z, \nu + 1}(t) + \mathcal{O}(h^{\nu + 1}),
        \end{align} 
    where
        \begin{align}\label{eqn: y_1 and z_1 expansion IPIRK}
            y_1 &= \psi_y(y_0,z_0,\lambda_0,h) = y_0 + h\phi_y(y_0,z_0,\lambda_0,h)\\
            \tilde{z}_1 &= \psi_z(y_0,z_0,\lambda_0,h) = z_0 + h\phi_z(y_0,z_0,\lambda_0,h),
        \end{align}
     $\mu = \min\{p,2q-1,q+r\}$, and $\nu = \min\{p,2q-2,q+r\}$
    \end{subequations}

 \begin{theorem}\label{thm: local error theorem for reverse IPIRK}
    Consider the one step IPIRK-DAE3 method \ref{def:IPIRK-DAE3} with local error expansions \eqref{eqn: local error expansion IPIRK}. Then the reverse IPIRK-DAE3 method \eqref{eqn: reverse IPIRK system} with

    \begin{subequations}\label{eqn: y1^* and tilde-z1^* local error reverse IPIRK}
    \begin{align}
        q_1 &= \tilde{\psi_y}(y_0,z_0,\lambda_0,h) = y_0 + h\tilde{\phi_y}(y_0,z_0,\lambda_0,h)
    \end{align}
    and 
    \begin{align}
       p_1 &= \tilde{\psi_z}(y_0,z_0,\lambda_0,h) = z_0 + \tilde{\phi_z}(y_0,z_0,\lambda_0,h) 
    \end{align}
    \end{subequations}
    has the local error expansion of the form
    \begin{subequations}
    \begin{align*}
        y(t + h) - \tilde{\psi_y}(y(t),z(t),\lambda(t),h) &= h^{\mu + 1}(-1)^{\mu}e_{y,\mu+1}(t) + \mathcal{O}(h^{\mu + 1}),\\
        z(t + h) - \tilde{\psi_z}(y(t),z(t),\lambda(t),h) &= h^{\nu + 1}(-1)^{\nu} e_{z,\nu + 1}(t) + \mathcal{O}(h^{\nu + 1}).
    \end{align*}
    \end{subequations}
\end{theorem}
\begin{proof} 
The proof follows the approach developed in \cite{HaNW93}. By replacing $h$ with $-h$ and $t$ with $t+h$, \eqref{eqn: local error expansion IPIRK} becomes
\begin{subequations}
\begin{align*}
      y(t) + (h)^{\mu + 1}(-1)^{\mu}e_{y,\mu + 1}(t + h) + \mathcal{O}(h^{\mu + 1})  &=  \psi_y(y(t+h),z(t+h),\lambda(t+h), -h)\\
    z(t) + (h)^{\nu + 1}(-1)^{\nu}e_{z, \nu + 1}(t+h) + \mathcal{O}(h^{\nu + 1})  &= \psi_z(y(t+h),z(t+h),\lambda(t+h),-h).
\end{align*}
\end{subequations}
By using the definition of the reverse IPIRK-DAE3 method \eqref{eqn: reverse IPIRK system}, and applying Taylor expansion, we obtain

\begin{subequations}
\begin{equation*}
   \begin{split}
       y(t+h)  &= y(t) + h^{\mu + 1}(-1)^{\mu}e_{y,\mu + 1}(t + h) + \mathcal{O}(h^{\mu + 1}) \\
       +& h\tilde{\phi_y}\left(y(t) ,z(t),\lambda(t),h\right) + \mathcal{O}(h^{\min\{\mu +1, \nu + 1\} + 1}),
   \end{split}
   \end{equation*}
   \begin{equation*}
   \begin{split}
       z(t+h) &= z(t) + h^{\nu + 1}(-1)^{\nu}e_{z, \nu + 1}(t+h) + \mathcal{O}(h^{\nu + 1})\\
       +& h\tilde{\phi_z}\left(y(t) ,z(t),\lambda(t),  ,h\right) + \mathcal{O}(h^{\min\{\mu + 1, \nu + 1\} + 1}).
  \end{split}
\end{equation*}
\end{subequations}

Since $\mu = \min\{p,2q-1,q+r\}$ and $\nu = \min\{p,2q-2,q+r\}$, then $\mu + 1 = \min\{p+1,2q,q+r+1\}$ and $\nu + 1 = \min\{p+1,2q-1,q+r+1\}$. Therefore, we have
\begin{subequations}\label{eqn: local error 1st bound - reverse IPIRK}
    \begin{equation*}
      y(t+h) = \left(y(t) +  h\tilde{\phi_y}\left(y(t) ,z(t),\lambda(t) ,h\right) \right) +  h^{\mu + 1}(-1)^{\mu}e_{y,\mu + 1}(t + h) + \mathcal{O}(h^{\mu +1})
   \end{equation*}
   \begin{equation*}
       z(t+h) = z(t) + h\tilde{\phi_z}\left(y(t) ,z(t), \lambda(t)  ,h\right) + h^{\nu + 1}(-1)^{\nu}e_{z, \nu + 1} + \mathcal{O}(h^{ \nu + 1}).
\end{equation*}
\end{subequations}
Using \eqref{eqn: y1^* and tilde-z1^* local error reverse IPIRK}, we get

\begin{subequations}
  \begin{align}
      y(t + h) - \tilde{\psi_y}(y(t),z(t),h) &=  h^{\mu + 1}(-1)^{\mu}e_{y,\mu + 1}(t + h) + \mathcal{O}(h^{\mu +1})\\
      z(t+h) - \tilde{\psi_z}(y(t),z(t),\lambda(t),h) &= h^{\nu + 1}(-1)^{\nu }e_{z, \nu + 1} + \mathcal{O}(h^{ \nu + 1}),
  \end{align}
\end{subequations} which concludes the theorem.
\end{proof}
\begin{remark}
    The above Theorem \ref{thm: local error theorem for reverse IPIRK} concludes that the local error of the reverse IPIRK-DAE3 method is 
    \begin{subequations}
        \begin{align*}
            y(t+h) - y_1^* = \mathcal{O}(h^{\mu + 1})\\
            z(t+h) - \tilde{z}_1^* = \mathcal{O}(h^{\nu + 1}),
        \end{align*}
    \end{subequations}
    where   $\mu = \min\{p,2q-1,q+r\}$, and $\nu = \min\{p,2q-2,q+r\}$.
\end{remark}  

\section{Modified Newton iterations}
  \label{Modified Newton iterations}
Finally, we investigate the convergence of modified Newton iterations for the solution of the nonlinear equations of IPIRK-DAE3 methods. Let
\begin{eqnarray*}
    Y &\!:=\!& \left( Y_1, Y_2, \dots,Y_s \right) \in \mathbb{R}^{sd_y} ,\quad  Z := \left( Z_1, Z_2, \dots, Z_s \right) \in \mathbb{R}^{sd_z},\\ \Lambda &\!:=\!& \left( \Lambda_1, \Lambda_2, \dots, \Lambda_s \right) \in \mathbb{R}^{sd_{\lambda}},
\end{eqnarray*}
and consider the system of nonlinear equations
\begin{subequations}
\begin{eqnarray}\label{eqn: sytsem 1 newton iterations}
    Y &\!=\!& \mathbbm{1}_s \otimes y_0 + h\left( A \otimes I \right) F(Y,Z) \\
                   Z &\!= \!& \mathbbm{1}_s \otimes z_0 + h\left( A \otimes I \right) K(Y,Z,\Lambda)\\
                   G(Y) &\!= \!& 0,
\end{eqnarray}
\end{subequations}
where
\begin{eqnarray*}
    F(Y,Z) &\!:=\!& \begin{pmatrix} f(Y_1,Z_1)\\ f(Y_2, Z_2)\\ \vdots\\ f(Y_s,Z_s)\end{pmatrix} \in \mathbb{R}^{sd_y}, \\
 K(Y,Z,\Lambda) &\!:=\!& \begin{pmatrix}k(Y_1,Z_1,\Lambda_1)\\ k(Y_2, Z_2, \Lambda_2)\\ \vdots\\ k(Y_s, Z_s, \Lambda_s)\end{pmatrix}\in\mathbb{R}^{sd_z} , \\
 G(Y) &\!:=\!& \begin{pmatrix} g(Y_1)\\ g(Y_2)\\ \vdots\\ g(Y_s) \end{pmatrix}, \quad \mathbbm{1}_s = \begin{pmatrix} 1\\1\\ \vdots\\ 1 \end{pmatrix} \in \mathbb{R}^{s \times 1}.
\end{eqnarray*}

Eliminating $Y$ from \eqref{eqn: sytsem 1 newton iterations}, we obtain an equivalent system
\begin{align}\label{eqn: R(Y,Z,U) definition newton iterations}
    R_h(Y,Z,\Lambda) := \begin{bmatrix} 
                   Y - \mathbbm{1}_s \otimes y_0 - h\left( A \otimes I \right) F(Y,Z) \\
                   Z - \mathbbm{1}_s \otimes z_0 - h\left( A \otimes I \right) K(Y,Z,\Lambda)\\
                   \frac{1}{h^2}G(\mathbbm{1}_s \otimes y_0 + h\left( A \otimes I \right) F(Y,Z))
                \end{bmatrix} = 0.
\end{align}
Inserting  the values of $Y$ and $Z$ from \eqref{eqn: sytsem 1 newton iterations} into $\frac{1}{h^2}G(\mathbbm{1}_s \otimes y_0 + h\left( A \otimes I \right) F(Y,Z))$, the above system becomes 

\begin{align}\label{eqn: R(Y,Z,U) definition 2 newton iterations}
 R_{h}(Y,Z,\Lambda) &:=  \begin{bmatrix} 
       Y - \mathbbm{1}_s \otimes y_0 - h\left( A \otimes I \right) F(Y,Z) \\
                   Z - \mathbbm{1}_s \otimes z_0 - h\left( A \otimes I \right) K(Y,Z,\Lambda)\\
                   \frac{1}{h^2}G\left(\mathbbm{1}_s \otimes y_0 + h\left( A \otimes I \right) F\left(\varsigma\right)\right)
                \end{bmatrix} = 0,
\end{align}
where \[F\left(\varsigma \right) = F\left(\mathbbm{1}_s \otimes y_0 + h\left( A \otimes I \right) F(Y,Z),\, \mathbbm{1}_s \otimes z_0 + h\left( A \otimes I \right) K(Y,Z,\Lambda) \right).\]

The Jacobian matrix of the left hand side of the above system is given by
\begin{equation}\label{eqn: DR(Y,Z,U) definition first with Z}
\begin{gathered}
    DR_h(Y,Z,\Lambda) =\\[3pt]
\begin{bmatrix}
                  I_s\otimes I_{d_y} - h(A \otimes I_{d_y})\{f_y\} & -h (A \otimes I_{d_y})\{f_z\}  & 0\\
                  -h(A \otimes I_{d_z})\{k_y\}  &  I_s\otimes I_{d_z} - h(A \otimes I_{d_z})\{k_z\} & -h(A \otimes I_{d_z})\{k_{\lambda}\} \\
                  \gamma_{1} & \gamma_2 & \gamma_3
               \end{bmatrix},
    \end{gathered}
\end{equation}
where 
\begin{eqnarray*}
    \gamma_1 &\!=\!& \{g_y\}(A \otimes I_{d_y})\left(\{f_y\}(A\otimes I){d_y}\{f_y\} + \{f_z\}(A\otimes I_{d_z}) \{k_y\}\right) \\
    \gamma_2 &\!=\!& \{g_y\}(A \otimes I_{d_y}) \left( \{f_y\}(A \otimes I_{d_y})\{f_z\} + \{f_z\}(A \otimes I_{d_z}) \{k_z\} \right)\\
    \gamma_3 &\!=\!& \{g_y\}(A \otimes I_{d_y})\{f_z\}(A \otimes I_{d_z})\{k_{\lambda}\},
\end{eqnarray*}
and
\begin{eqnarray*}
\{f_y\} &\!=\!& blockdaig\{f_y(Y_1,Z_1), \dots, f_y(Y_s,Z_s)\},\\
\{f_z\} &\!=\!& blockdaig\{f_z(Y_1,Z_1), \dots, f_z(Y_s,Z_s)\},\\
\{k_y\} &\!=\!& blockdaig\{k_y(Y_1,Z_1,\Lambda_1), \dots, k_y(Y_s,Z_s,\Lambda_s)\},\\
\{k_z\} &\!=\!& blockdaig\{k_z(Y_1,Z_1,\Lambda_1), \dots, k_z(Y_s,Z_s,\Lambda_s)\},\\
\{k_{\lambda}\} &\!=\!& blockdaig\{k_{\lambda}(Y_1,Z_1,\Lambda_1), \dots, k_{\lambda}(Y_s,Z_s,\Lambda_s)\},\\
\{g_y\} &\!=\!& blockdaig\{g_y(Y_1), \dots, g_y(Y_s)\}.
\end{eqnarray*}

\noindent
For $y_0, \, z_0 $ and  $\lambda_0$ satisfying \[g(y_0) = 0, \, g_yf(y_0,z_0) = 0, \,\left( g_{yy}(f,f) + g_yf_yf + g_yf_zk \right)(y_0, z_0, \lambda_0)  = 0,\] 

\noindent
we have 

\[R_{h=0}(\mathbbm{1}_s \otimes y_0, \mathbbm{1}_s \otimes z_0, \mathbbm{1}_s \otimes \lambda_0),\]
and since $g_yf_zk_{\lambda}$ is non-singular in the neighborhood of the solution of \eqref{eqn: index 3 DAEs}, we have
\[DR_{h=0}(\mathbbm{1}_s \otimes y_0, \mathbbm{1}_s \otimes z_0, \mathbbm{1}_s \otimes \lambda_0)  = \begin{bmatrix}
     I_s \otimes I_{d_y}  & 0 & 0\\
     0 & I_s \otimes I_{d_z} & 0\\
     \alpha_1 & \alpha_2 & A^2 \otimes \{g_yf_zk_{{\lambda}}\}_0
\end{bmatrix}\]
 is non-singular, where
 \begin{eqnarray*}
 \alpha_1 &\!=\!& A^2 \otimes \{g_y\left( f_yf_y + f_zk_y\right)\}_0 ,\\
  \alpha_2 &\!=\!& A^2 \otimes \{g_y \left( f_yf_z + f_zk_z\right)\}_0,\\
  \{g_y\left( f_yf_y + f_zk_y\right)\}_0 &\!= \!& g_y(y_0)\left( f_y(y_0,z_0)f_y(y_0,z_0) + f_z(y_0,z_0)k_y(y_0,z_0,\lambda_0)\right),\\
  \{g_y \left( f_yf_z + f_zk_z\right)\}_0 &\! = \!& g_y(y_0)\left( f_y(y_0,z_0)f_z(y_0,z_0) + f_z(y_0,z_0)k_z(y_0,z_0,\lambda_0)\right),\\
  \{g_yf_zk_{{\lambda}}\}_0 &\! = \!& g_y(y_0)f_z(y_0,z_0)k_{{\lambda}}(y_0,z_0,\lambda_0).
  \end{eqnarray*}
  Hence, from the Implicit Function Theorem, we have local existence and uniqueness of a solution $(Y(h),Z(h), \Lambda(h))$ to \eqref{eqn: R(Y,Z,U) definition 2 newton iterations} for $|h|$ sufficiently small.

  We now consider modified Newton iterations
\begin{align}\label{eqn: modified Newton internal stages IPIRK}
    J\begin{bmatrix}
        \Delta Y^{(k)}\\
        \Delta Z^{(k)}\\
        \Delta \Lambda^{(k)}
    \end{bmatrix} = -R_h(Y^{(k)},Z^{(k)}, \Lambda^{(k)}), \quad \begin{bmatrix}
                              Y^{(k+1)}\\
                              Z^{(k+1)}\\
                              \Lambda^{(k+1)}
                          \end{bmatrix} = \begin{bmatrix}
                              Y^{(k)}\\
                              Z^{(k)}\\
                              \Lambda^{(k)}
                          \end{bmatrix} + \begin{bmatrix}
                              \Delta Y^{(k)}\\
                              \Delta Z^{(k)}\\
                              \Delta \Lambda^{(k)}
                          \end{bmatrix},
\end{align}
with an approximate Jacobian
\begin{eqnarray*}
    J &\!:=\!&  \begin{bmatrix}
                  I_{s} \otimes I_{d_y} && -hA\otimes f_z && 0\\
                  0  &&  I_s \otimes I_{d_s}  && -hA \otimes k_{\lambda} \\
                  0 && 0 && A^2 \otimes  g_yf_zk_{\lambda}
               \end{bmatrix} \approx DR_h(Y^{(k)},Z^{(k)}, \Lambda^{(k)}),
\end{eqnarray*}
where $f_z := f_z(\eta, \xi)$, $g_y := g_y(\eta,\xi)$, and $k_{\lambda} := k_{\lambda}(\eta,\xi,\nu)$ correspond to some values $s,  \, \eta, \, \xi, $ and $\nu$ such that $t_0 = s +  \mathcal{O}(h),\, y_0 = \eta + \mathcal{O}(h)$, $z_0 = \xi + \mathcal{O}(h)$, and $\nu = \lambda_0 + \mathcal{O}(h)$. Rather that solving the linear system $g_yf_zk_{\lambda} \Delta \lambda = r$, we consider the following equivalent system
\[\begin{bmatrix}\label{eqn: Phi(Y,Z,U) definition}
    I_{d_y} & -f_z & 0 \\
    0 & I_{d_z} & -k_{\lambda}\\
    g_y & 0 & 0
\end{bmatrix} \begin{bmatrix}
                 \Delta y\\
                 \Delta z\\
                 \Delta \lambda
              \end{bmatrix} = \begin{bmatrix}
                  0 \\
                  0\\
                  r
              \end{bmatrix}.\]
             We therefore avoid the explicit matrix multiplication of $g_y,\,f_z$ with $k_{\lambda}$. 

\noindent              
The modified Newton iterations \eqref{eqn: modified Newton internal stages IPIRK} can be viewed as fixed point iterations 
\begin{equation}\label{eqn: Phi(Y,Z,U) definition}
\begin{bmatrix}
        Y^{(k+1)}\\
        Z^{(k+1)}\\
        \Lambda^{(k+1)}
        \end{bmatrix}= \Phi_h(Y^{(k)},Z^{(k)},\Lambda^{(k)}): = \begin{bmatrix}
              Y^{(k)}\\
              Z^{(k)}\\
              \Lambda^{(k)}
        \end{bmatrix} - J^{-1}R_h(Y^{(k)},Z^{(k)}, \Lambda^{(k)})
             .
\end{equation}
The exact solution $(Y(h),Z(h),\Lambda(h))$ is a fixed point iteration; that is, \[(Y(h),Z(h),\Lambda(h)) = \Phi_h(Y(h),Z(h),\Lambda(h)).\] Observe that the matrix $J$ has a bounded inverse, which is given by
\begin{align}\label{eqn: inv of J}
    J^{-1} = \begin{bmatrix}
                I_s \otimes I_{d_y} && h(A \otimes f_z) && h^{2}f_zk_{\lambda}(g_yf_zk_{\lambda})^{-1}\\
                0 && I_s \otimes I_{d_z} && h\left(A^{-1} \otimes  k_{\lambda}(g_yf_zk_{\lambda})^{-1}\right) \\
                0 && 0 &&  \left( A^{-2} \otimes (g_yf_zk_{\lambda})^{-1} \right) 
             \end{bmatrix},
\end{align}
where the functions are evaluated at $(\eta,\xi,\nu)$. This justifies the use of the system of equations \eqref{eqn: R(Y,Z,U) definition 2 newton iterations} instead of the original system \eqref{eqn: sytsem 1 newton iterations}.  Observe that from \eqref{eqn: Phi(Y,Z,U) definition}, we can deduce \[D\Phi_h(Y,Z,\Lambda) = I  - J^{-1}DR_h(Y,Z,\Lambda).\] From equations \eqref{eqn: inv of J} and \eqref{eqn: DR(Y,Z,U) definition first with Z}, we get \begin{align}\label{eqn inv J DR(Y,Z,U) value}
      J^{-1}DR_h(Y,Z,\Lambda) = \begin{bmatrix}
                                    D_{FY}(Y,Z,\Lambda) & D_{FZ}(Y,Z,\Lambda) & D_{F\Lambda}(Y,Z,\Lambda)\\
                                    D_{KY}(Y,Z,\Lambda) & D_{KZ}(Y,Z, \Lambda) & D_{K\Lambda}(Y,Z,\Lambda)\\
                                    D_{GY}(Y,Z,\Lambda) & D_{GZ}(Y,Z,\Lambda) & D_{G\Lambda}(Y,Z,\Lambda)
                                  \end{bmatrix},
\end{align}
where for $(Y,Z,\Lambda)$ satisfying  $(Y,Z,\Lambda) - (\mathbbm{1}_s \otimes y_0, \mathbbm{1}_s \otimes z_0, \mathbbm{1}_s \otimes \lambda_0) = \mathcal{O}(h)$, we have

\begin{align*}
    D_{FY}(Y,Z,\Lambda)  =&\,  I  - h(A \otimes I_{d_y})\{f_y\}_0 + \mathcal{O}(h^2) - h^2(A^2 \otimes I_{d_y}) \{f_zk_y\}_0 + \mathcal{O}(h^2)\\
    &+ h^2(A^2 \otimes I_{d_y})\{f_zk_{\lambda}\left( g_yf_yf_y + g_yf_zk_y \right)\}_0 + \mathcal{O}(h^3) \\
    =&\, I + \mathcal{O}(h)\\
    D_{FZ}(Y,Z,\Lambda) =&\, -h(A \otimes I_{d_y})\{f_z\}_0 + \mathcal{O}(h^2) \\
    &+ h(A \otimes I_{d_y})\{f_z\}_0 - h^2(A^2 \otimes I_{d_y})\{f_zk_z\}_0 + \mathcal{O}(h^2)\\
    &+ h^2(A^2 \otimes I_{d_y})\{f_zk_{\lambda}(g_yf_zk_{\lambda})^{-1}(g_yf_yf_z + g_yf_zk_z) \}_0 + \mathcal{O}(h^3) \\
    =&\, \mathcal{O}(h^2)\\
    D_{F\Lambda}(Y,Z,\Lambda) =&\,  -h^2(A^2 \otimes I_{d_y})\{f_zk_{\lambda}\}_0 + \mathcal{O}(h^3) + h^2(A^2 \otimes I_{d_y})\{f_zk_{\lambda}\}_0 + \mathcal{O}(h^3)\\
    =&\, \mathcal{O}(h^3)\\
    D_{KY}(Y,Z,\Lambda) =&\, -h(A \otimes I_{d_z})\{k_y\}_0\\
    &+ h(A \otimes I_{d_z})\{k_{\lambda}(g_yf_zk_{\lambda})^{-1}g_y(f_yf_y + f_zk_y)\}_0 + \mathcal{O}(h^2) \\
    =&\, \mathcal{O}(h)\\
    D_{KZ}(Y,Z,\Lambda) =&\, I - h(A \otimes I_{d_z})\{k_z\}_0 + \mathcal{O}(h^2)\\
    &+ h(A \otimes I_{d_z})\{k_{\lambda}(g_yf_zk_{\lambda})^{-1}(g_yf_yf_z + g_yfzk_z)\}_0 +  \mathcal{O}(h^2) \\
    =&\, I + \mathcal{O}(h)\\
    D_{K\Lambda}(Y,Z,\Lambda) &= -h(A \otimes I_{d_z})\{k_{\lambda}\}_0 + h(A \otimes I_{d_z})\{k_{\lambda}\}_0 + \mathcal{O}(h^2) = \mathcal{O}(h^2)\\
    D_{GY}(Y,Z,\Lambda) &= \{(g_yf_zk_{\lambda})^{-1}(g_yf_yf_y + g_yf_zk_y)\}_0 + \mathcal{O}(h) = \mathcal{O}(1)\\
    D_{GZ}(Y,Z,\Lambda) &= \{(g_yf_zk_{\lambda})^{-1}(g_yf_yf_z + g_yf_zk_z)\}_0 + \mathcal{O}(h) = \mathcal{O}(1)\\
    D_{G\Lambda}(Y,Z,\Lambda) &= I + \mathcal{O}(h).
\end{align*}
This implies that 
\begin{align}\label{eqn: DPhi matrix}
D\Phi_h(Y,Z,\Lambda) = \begin{bmatrix}
                            \mathcal{O}(h) & \mathcal{O}(h^2) & \mathcal{O}(h^3)\\
                            \mathcal{O}(h) & \mathcal{O}(h) & \mathcal{O}(h^2)\\
                            \mathcal{O}(1) & \mathcal{O}(1) & \mathcal{O}(h)
                         \end{bmatrix}
\end{align}

\noindent
For $h = 0$, the spectral radius of the Jacobian $D\Phi_h(Y,Z,\Lambda)$ at the fixed point $(Y(h),Z(h),\Lambda(h))$ satisfies
\[\rho(D\Phi_h(Y(h),Z(h),\Lambda(h))|_{h=0}) = 0.\] Therefore, by continuity, we obtain 
\[\rho(D\Phi_h(Y(h),Z(h),\Lambda(h))) <1\]
for $|h|<h_{\max}$ for some $h_{max}>0$. Thus, for $|h|<h_{max}$, $\Phi_h$ is a local contraction mapping about $(Y(h),Z(h),\Lambda(h))$. For $(Y^{(k)},Z^{(k)},\Lambda^{(k)})$ satisfying $(Y^{(k)},Z^{(k)},\Lambda^{(k)})-(\mathbbm{1}_s \otimes y_0, \mathbbm{1}_s \otimes z_0, \mathbbm{1}_s \otimes \lambda_0) = \mathcal{O}(h)$, we have
\begin{equation}\label{eqn: Y(h) - Y(k+1) relations with M matrix}
\begin{split}
    \begin{bmatrix}
        Y(h) - Y^{(k+1)}\\
        Z(h) - Z^{(k+1)}\\
        \Lambda(h) - \Lambda^{(k+1)}
    \end{bmatrix} &= \Phi_h(Y(h), Z(h), \Lambda(h)) - \Phi_h(Y^{(k)},Z^{(k)}, \Lambda^{(k)}) \\
    &= \mathcal{M}_h \begin{bmatrix}
        Y(h) - y^{(k)}\\
        Z(h) - Z^{(k)}\\
        \Lambda(h) - \Lambda^{(k)},
    \end{bmatrix}
\end{split}
\end{equation}
where
\[\mathcal{M}_h := \int_{0}^1 D\Phi_h(Y(h)+ \tau \Delta Y, Z(h) + \tau  \Delta Z, \Lambda(h) + \tau \Delta \Lambda) \, d\tau = \begin{bmatrix}
                            \mathcal{O}(h) & \mathcal{O}(h^2) & \mathcal{O}(h^3)\\
                            \mathcal{O}(h) & \mathcal{O}(h) & \mathcal{O}(h^2)\\
                            \mathcal{O}(1) & \mathcal{O}(1) & \mathcal{O}(h)
                         \end{bmatrix}\]
from \eqref{eqn: DPhi matrix} where $\Delta Y = Y^{(k)} - Y(h),\, \Delta Z = Z^{(k)} - Z(h),$ and $\Lambda^{(k)} - \Lambda(h)$. Hence, assuming $Y(h) - Y^{(0)} = \mathcal{O}(h^{m+1})$, $Z(h) - Z^{(0)} = \mathcal{O}(h^{m})$, and $\Lambda(h) = \Lambda^{(0)} = \mathcal{O}(h^{m-1})$ for $m \geq 2$, we obtain for $k \geq 0$
\[Y(h) - Y^{(k)} = \mathcal{O}(h^{k+m+1}), \quad Z(h) - Z^{(k)} = \mathcal{O}(h^{k+m}), \quad \Lambda(h) - \Lambda^{(k)} = \mathcal{O}(h^{k+m-1}),\]

i.e., a factor of $h$ is gained at every fixed point iteration. This can be deduced by induction from the following relations
\begin{align*}
    Y(h) - y^{(k+1)} &= \mathcal{O}(h\|Y(h) - Y^{(k)}\| + h^2\|Z(h) - Z^{(k)}\| + h^3\|\Lambda(h) - \Lambda^{(k)}\|)\\
    h\, \left(Z(h) - Z^{(k+1)}\right) &= \mathcal{O}(h^2\|Y(h) - Y^{(k)}\| + h^2\|Z(h) - Z^{(k)}\| + h^3\|\Lambda(h) - \Lambda^{(k)}\|)\\
    h^2\, \left( \Lambda(h) - \Lambda^{(k+1)} \right) &= \mathcal{O}(h^2\|Y(h) - Y^{(k)}\| + h^2\|Z(h) - Z^{(k)}\| + h^3\|\Lambda(h) - \Lambda^{(k)}\|)
\end{align*}
which comes from \eqref{eqn: Y(h) - Y(k+1) relations with M matrix}.

Next, we consider the non-linear system involving the IPIRK-DAE3 solution $\tilde{z}_1$ and the perturbed internal stage $\overline{\Lambda}_s$. 
\begin{subequations}
\begin{align}\label{eqn: solution system ipirk}
    \tilde{z}_1 - z_0 - h\sum_{j=1}^s b_jk(Y_j,Z_j,\Lambda_j) - hb_sk(Y_s,Z_s,\overline{\Lambda}_s) &=0\\
    g_y(y_1)f(y_1, \tilde{z}_1) &=0.
\end{align}
\end{subequations}

Define
\begin{align}
  \tilde{R}_h( \overline{\Lambda}_s) := 
                                     g_y(y_1)f(y_1, \tilde{z}_1)
                                  = 0.
 \end{align}             

Substituting the value of $\tilde{z}_1$ from \eqref{eqn: solution system ipirk}, 
$\tilde{R}_h(\Pi_s)$ becomes
\begin{align}\label{eqn: tilde R-h system}
  \tilde{R}_h(\overline{\Lambda}_s) :=                                    \frac{1}{h}g_y(y_1)f(\,y_1,\,  z_0 + h\sum_{j=1}^s b_jk(Y_j,Z_j,\Lambda_j) + hb_sk(Y_s,Z_s,\overline{\Lambda}_s) \, ) = 0.
\end{align}
Its Jacobian is given by
\begin{align}
    D \tilde{R}_h(\overline{\Lambda}_s) &=  b_sg_yf_zk_{\lambda}(Y_s,Z_s,\overline{\Lambda}_s).
\end{align}
Recalling that $y_1 = Y_s, z_1 = Z_s$, we can write this as
\begin{align}
    D \tilde{R}_h( \overline{\Lambda}_s) = b_sg_yf_zk_{\lambda}(y_1,z_1,\overline{\Lambda}_s).
\end{align}
For $y_0, \, z_0$ and $\lambda_0$, satisfying 
\[g(y_0) = 0, \quad g_y(y_0)f(y_0,z_0) = 0, \, \left( g_{yy}(f,f) + g_yf_yf + g_yf_zk \right)(y_0, z_0, \lambda_0)  = 0\]
we have \[\tilde{R}_{h=0}(\lambda_0) = 0,\]
and since $b_s \neq 0$ and the matrix $g_yf_zk_{\lambda}$ is non-singular we have 
\[D\tilde{R}_{h=0}(\lambda_0) = b_sg_yf_zk_{\lambda}(y_0,z_0,\lambda_0)\]
is non-singular. Hence, from the Implicit Function Theorem, we have the local existence and uniqueness of a solution $( \overline{\Lambda}_s(h))$ to \eqref{eqn: tilde R-h system} for sufficiently small $|h|$.

We now consider modified Newton iterations
\begin{align}\label{eqn modified newton for solution ipirk}
    J \Delta \overline{\Lambda}_s^{(k)}
     = -\tilde{R}_h(\overline{\Lambda}_s^{(k)}), \quad 
                     \overline{\Lambda}_s^{(k+1)}
                   = \overline{\Lambda}_s^{(k)}
                                   + 
        \Delta \overline{\Lambda}_s^{(k)},
\end{align}
with Jacobian
\[ J := b_sg_yf_zk_{\lambda}(\eta,\xi,\nu)
        \approx D\tilde{R}_h(\overline{\Lambda}_s^{(k)}),
\]
where $\eta,\, \xi$ and $\nu$ satisfy $y_0 - \eta = \mathcal{O}(h)$, $z_0 - \xi = \mathcal{O}(h)$, and $\lambda_0 - \nu = \mathcal{O}(h)$. The modified Newton iterations \eqref{eqn modified newton for solution ipirk} can be written as fixed point iterations
\[ \overline{\Lambda}_s^{(k+1)} 
 = \tilde{\Phi}_h( \overline{\Lambda}_s^{(k+1)}): = 
                     \overline{\Lambda}^{(k)} -J^{-1}\tilde{R}_h(\overline{\Lambda}_s^{(k)}). \]
the exact solution $\overline{\Lambda}_s(h)$ is a fixed point of these iterations, i.e., $\overline{\Lambda}_s(h) = \tilde{\Phi}_h(\overline{\Lambda}_s(h))$. Notice that the matrix $J$ has a bounded inverse
\[J^{-1} = b_s^{-1}(g_yf_zk_{\lambda})^{-1}(\eta,\xi,\nu),\]
             which guaranties the usage of the system of equations \eqref{eqn: tilde R-h system} instead of the original system \eqref{eqn: solution system ipirk}. We thereby obtain the following
    \[ J^{-1}D\tilde{R}_h(\overline{\Lambda}_s) = I + \mathcal{O}(h).\]
   Hence,
    \[D\tilde{\Phi}_h(\overline{\Lambda}_s) = I - J^{-1}D\tilde{R}_h(\overline{\Lambda}_s) = \mathcal{O}(h).\]
    For $h \rightarrow 0$, the spectral radius of Jacobian $D\tilde{\Phi}_h(\overline{\Lambda}_s)$ at the fixed point $(\overline{\Lambda}_s(h))$ satisfies
    \[\rho(D\tilde{\Phi}_h(\overline{\Lambda}_s(h))|_{h=0}) = 0.\]
    Therefore, by continuity, we have \[\rho(D\tilde{\Phi}_h( \overline{\Lambda}_s(h))) < 1\]
    for $|h| < h_{\max}$ for some $h_{\max} >0$. Thus, for $|h| < h_{\max}$, $\tilde{\Phi}_h$ is a local contraction mapping about $(\overline{\Lambda}_s(h))$.

\FloatBarrier 
\section{A numerical experiment}
  \label{A numerical experiment} We have implemented the $s$-stage IPIRK-DAE3 and reverse IPIRK-DAE3 on the linear and nonlinear systems of semi-explicit index-3 DAEs, respectively. We have applied the $s$-stage Radau IIA IPIRK-DAE3 methods and the $s$-stage Radau I reverse IPIRK-DAEs methods for $s = 2$ and $s=3$ to the following nonlinear autonomous system of semi-explicit index-3 DAEs 
  \begin{equation}\label{eqn: nonlinear example}
      \begin{split}
          \dot{y}_1 = 2y_1y_2z_1z_2, \qquad \dot{y}_2 = - y_1y_2z_2^2,\\
          \dot{z}_1 = (y_1y_2 + z_1z_2)\lambda, \qquad \dot{z}_2 = -y_1y_2^2z_2^3\lambda^2,\\
          0 = y_1y_2^2 - 1
      \end{split}
  \end{equation}
  with consistent initial conditions $y_0 = (1,1)$
, $z_0 = (1,1)$, and $\lambda_0 = 1$ at $t_0 = 0$. The exact solution is given by $y_1(t) = z_1(t) = e^{2t}$, $y_2(t) = z_2(t) = e^{-t}$, and $\lambda(t) = e^t$. We have further applied the $s$-stage Lobatto IIIC IPIRK-DAE3 methods and the $s$-stage Lobatto$IIIC^*$ reverse IPIRK-DAE3 methods for $s = 3$ and $s=4$ to the following linear autonomous system of semi-explicit index-3 DAEs 
  \begin{equation}\label{eqn: linear example}
      \begin{split}
          \dot{y}_1 = 2y_1y_2z_1z_2, \qquad \dot{y}_2 = - y_1y_2z_2^2,\\
          \dot{z}_1 = (y_1y_2 + z_1z_2)\lambda, \qquad \dot{z}_2 = -y_1y_2^2z_2^2\lambda,\\
          0 = y_1y_2^2 - 1
      \end{split}
  \end{equation}
  with the same consistent initial conditions and the exact solution as the nonlinear system.

\begin{figure}[htbp]
\centering
\begin{minipage}{0.49\textwidth}
	\centering
	\includegraphics[width = 1.0\textwidth]{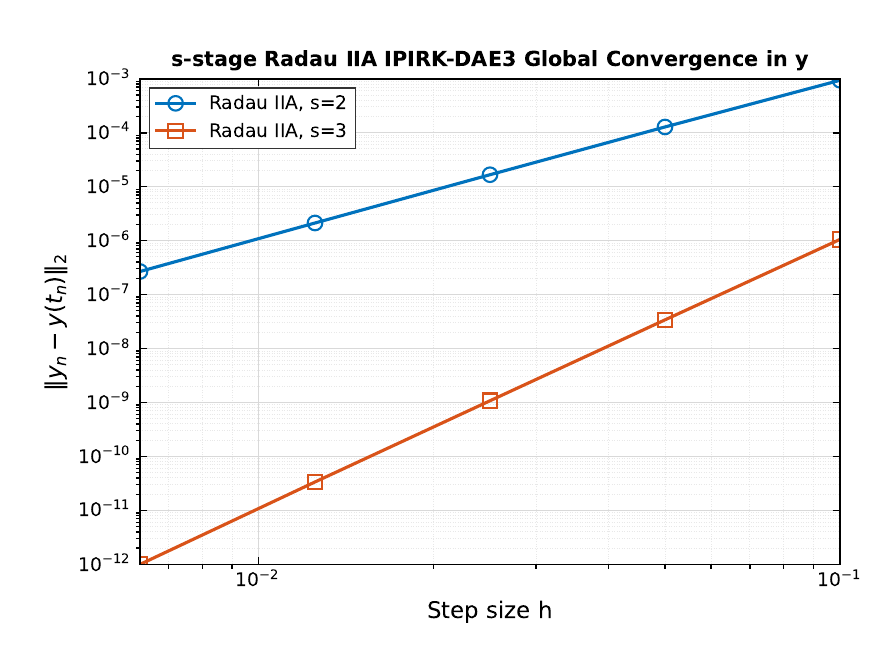}
\end{minipage} \hfill
\begin{minipage}{0.49\textwidth}
	\centering
	\includegraphics[width = 1.0\textwidth]{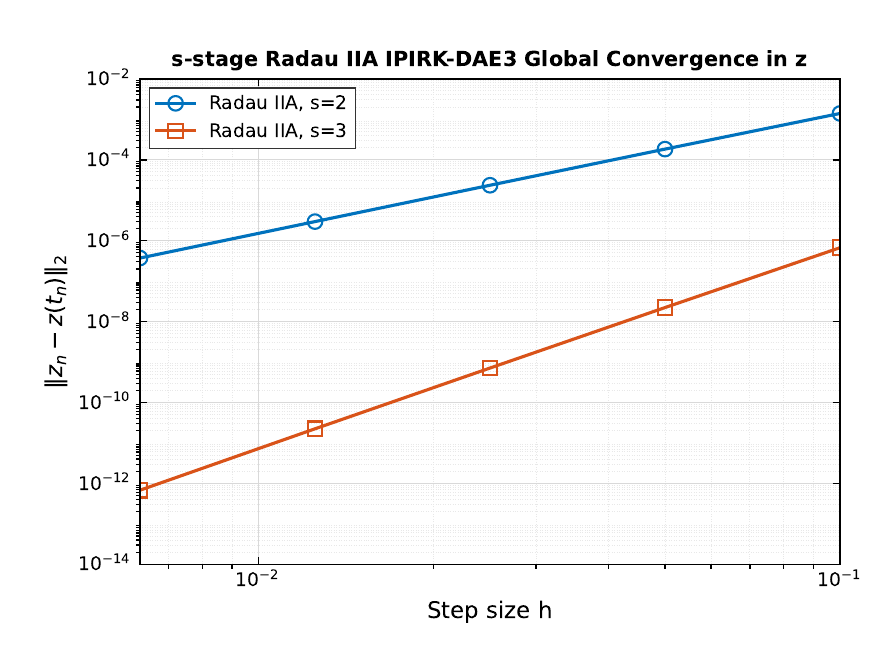}
\end{minipage}
\caption{Global Errors at $t_f = 1 = nh$ of two Radau IIA IPIRK-DAE3 methods applied to the nonlinear problem \eqref{eqn: nonlinear example} with constant step size h.}
\label{fig: Global Error nonlinear Radau IIA}
\end{figure}

In Fig. \ref{fig: Global Error nonlinear Radau IIA}, we have plotted the global errors of the $y$ and $z$ components at $t_f = 1 = nh$ as functions of the step size $h$ for these Radau IIA IPIRK-DAE3 methods. Logarithmic scales are used so that the curves appear as straight lines with a slope $k$ whenever the leading term of the error is $\mathcal{O}(h^k)$. The numerical results indicate a convergence order of $2s-1$ for the global errors in both the $y$ and $z$ components. These results are consistent with the theoretical estimates established in Corollary \ref{cor: global error radau IIA and lobatto IIIC - IPIRK-DAE3}, with the numerical experiment exhibiting higher convergence orders than those theoretically guaranteed.

\begin{figure}[htbp]
\centering
\begin{minipage}{0.49\textwidth}
	\centering
	\includegraphics[width = 1.0\textwidth]{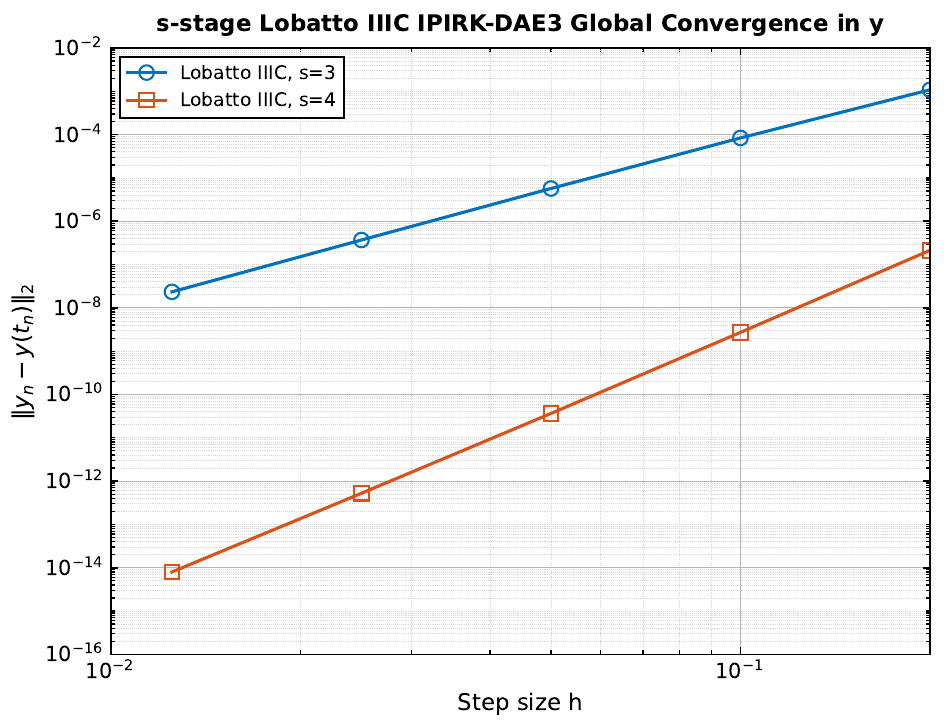}
\end{minipage} \hfill
\begin{minipage}{0.49\textwidth}
	\centering
	\includegraphics[width = 1.0\textwidth]{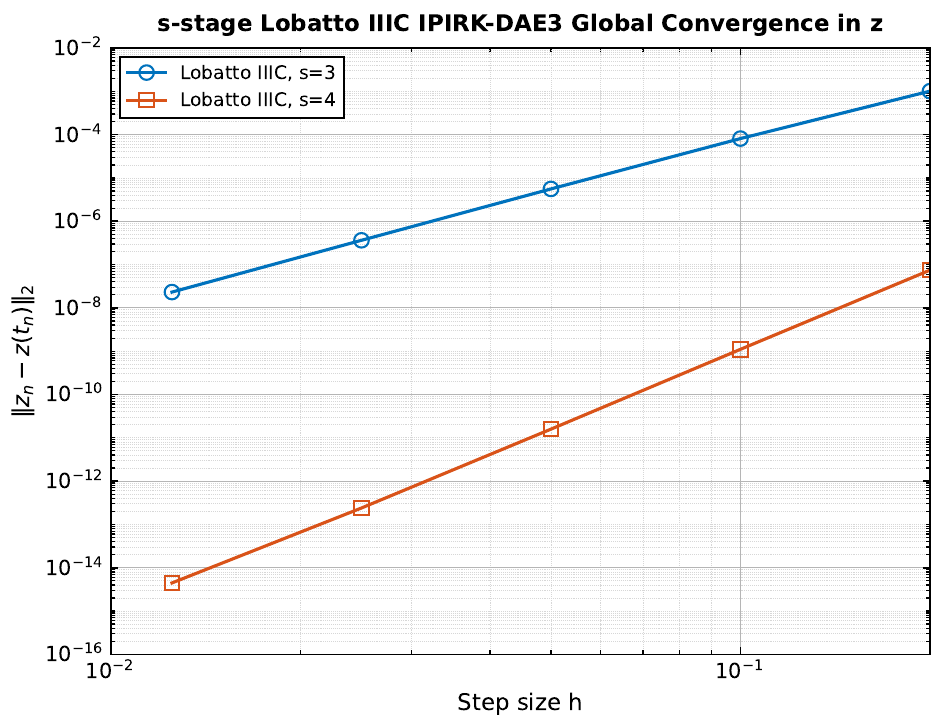}
\end{minipage}
\caption{Global Errors at $t_f = 1 = nh$ of two Lobatto IIIC IPIRK-DAE3 methods applied  to the linear problem \eqref{eqn: linear example} with constant step size h.}
\label{fig: Global Error linear Lobatto IIIC}
\end{figure}

In Fig. \ref{fig: Global Error linear Lobatto IIIC}, we have plotted the global errors of the $y$ and $z$ components at $t_f = 1 = nh$ as functions of the step size $h$ for these Lobatto IIIC IPIRK-DAE3 methods. The order for $s=3$ is $\mathcal{O}(h^4)$, and for $s=4$, it is $\mathcal{O}(h^6)$. The numerical results indicate a convergence order of $2s-2$ for the global errors in both the $y$ and $z$ components. These results are consistent with the theoretical estimates established in Corollary \ref{cor: global error radau IIA and lobatto IIIC - IPIRK-DAE3}, with the numerical experiment exhibiting higher convergence orders than those theoretically guaranteed.

\begin{figure}[htbp]
\centering
\begin{minipage}{0.49\textwidth}
	\centering
	\includegraphics[width = 1.0\textwidth]{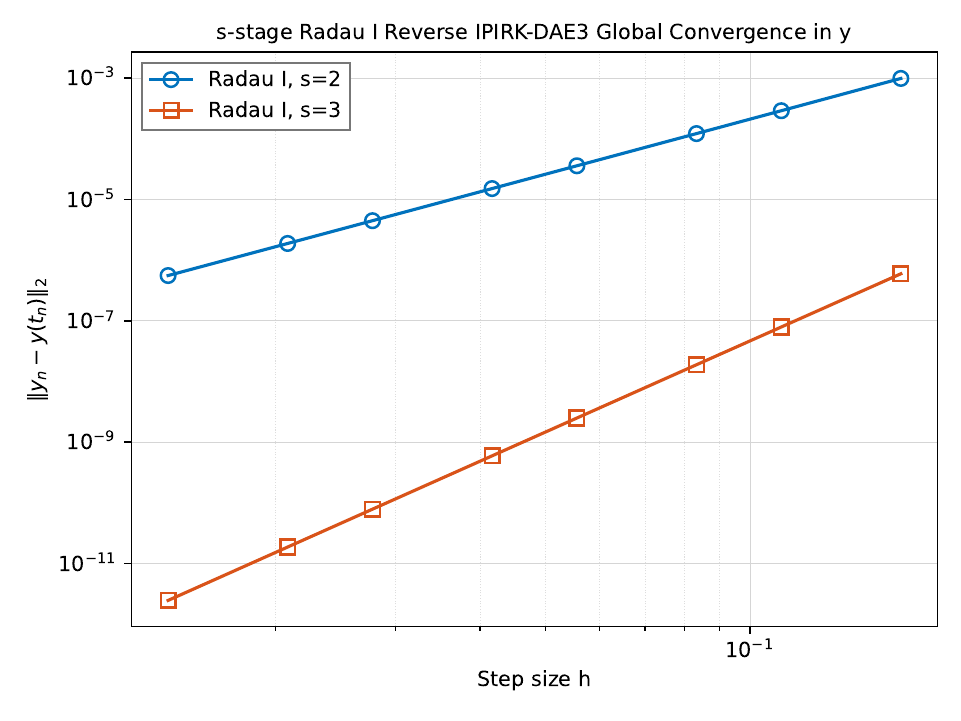}
\end{minipage} \hfill
\begin{minipage}{0.49\textwidth}
	\centering
	\includegraphics[width = 1.0\textwidth]{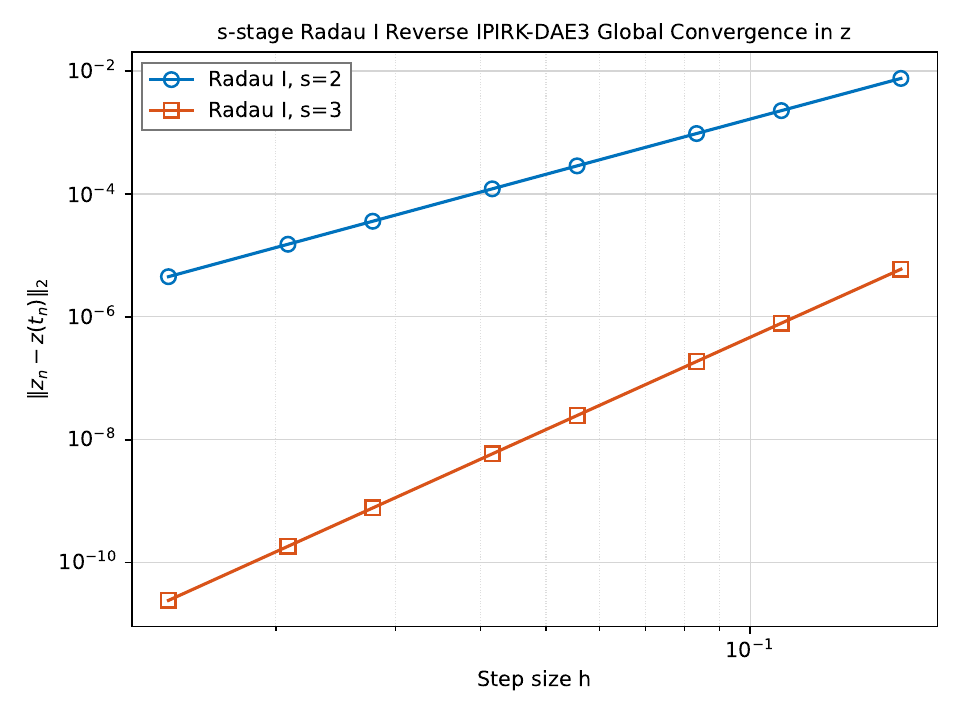}
\end{minipage}
\caption{Global Errors at $t_f = 1 = h$ of two Radau I Reverse IPIRK-DAE3 methods applied  to the non-linear problem \eqref{eqn: nonlinear example} with constant step size h.}
\label{fig: Global Error nonlinear RadauI reverseIPIRK}
\end{figure}

In Fig. \ref{fig: Global Error nonlinear RadauI reverseIPIRK}, we have the plotted local errors of the $y$ and $z$ components at $t_f = 1 = h$ as functions of the step size $h$ for the Radau I reverse IPIRK-DAE3 methods. The order for $s=2$ is $\mathcal{O}(h^3)$, and for $s=3$, it is $\mathcal{O}(h^5)$. The numerical results indicate a convergence order of $2s-1$ for the global errors in both the $y$ and $z$ components. These results are consistent with the theoretical estimates established in Theorem \ref{thm: local error theorem for reverse IPIRK}, with the numerical experiment exhibiting higher convergence orders than those theoretically guaranteed.

\begin{figure}[htbp]
\centering
\begin{minipage}{0.49\textwidth}
	\centering
	\includegraphics[width = 1.0\textwidth]{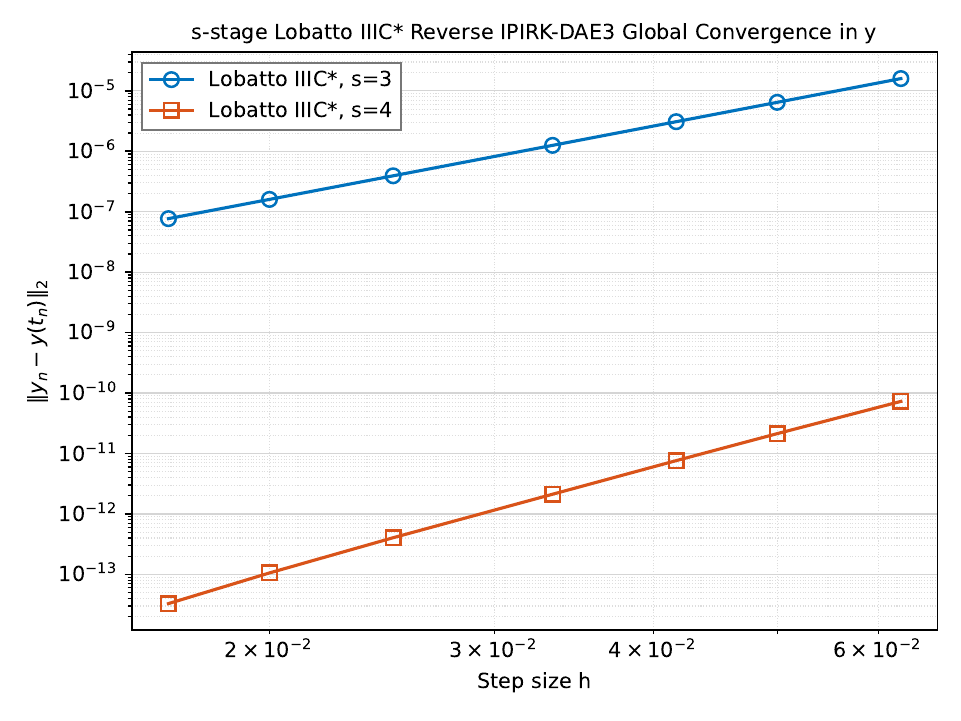}
\end{minipage} \hfill
\begin{minipage}{0.49\textwidth}
	\centering
	\includegraphics[width = 1.0\textwidth]{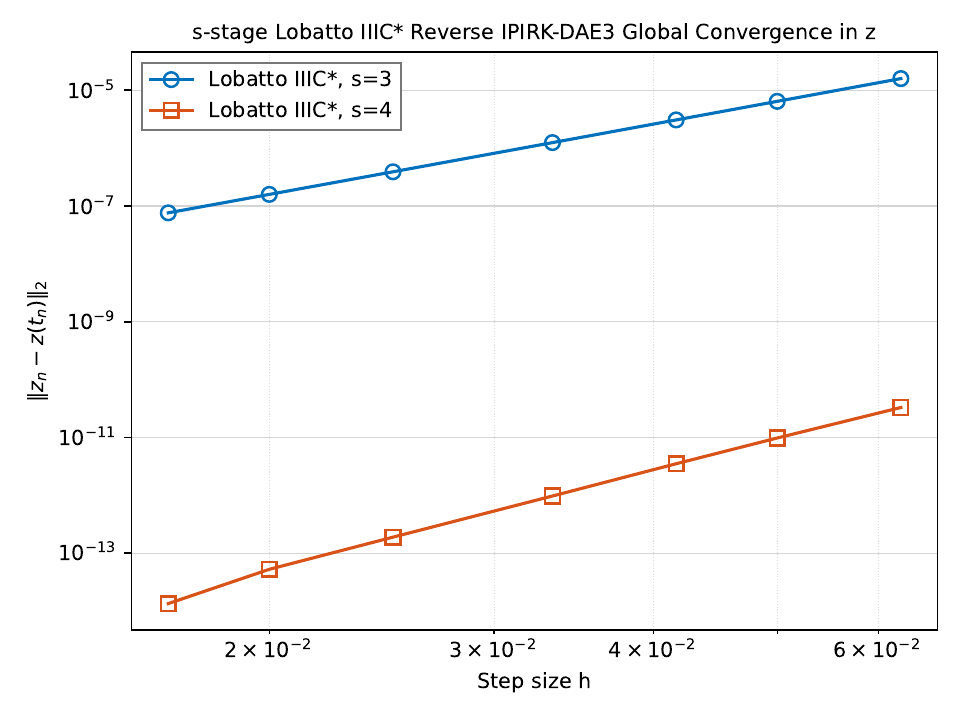}
\end{minipage}
\caption{Global Errors at $t_f = 1 = h$ of two Lobatto $IIIC^*$ Reverse IPIRK-DAE3 methods applied  to the linear problem \eqref{eqn: linear example} with constant step size h.}
\label{fig: Global Error linear Lobatto IIIC* reverseIPIRK}
\end{figure}

In Fig. \ref{fig: Global Error linear Lobatto IIIC* reverseIPIRK}, we have plotted the global errors of the $y$ and $z$ components at $t_f = 1 = h$ as functions of the step size $h$ for the Lobatto $IIIC^*$ reverse IPIRK-DAE3 methods. The order for $s=3$ is $\mathcal{O}(h^4)$ and for $s=4$, it is $\mathcal{O}(h^6)$. The numerical results indicate a convergence order of $2s-2$ for the global errors in both the $y$ and $z$ components. These results are consistent with the theoretical estimates established in Theorem \ref{thm: local error theorem for reverse IPIRK}, with the numerical experiment exhibiting higher convergence orders than those theoretically guaranteed.

The numerical experiments suggest that the proposed methods retain the classical order of the underlying Runge-Kutta methods in both differential components.  

\section{Conclusion}
  \label{Conclusion} In this paper, we have studied the numerical solution of the semi-explicit index-3 DAEs using IPIRK-DAE3 methods. While the standard IRK method fails to achieve the super-convergence of the $z-$component for the stiffly accurate methods, the projected numerical solution technique does so only at the expense of an additional Jacobian evaluation. We have proposed a novel approach that achieves the same order of accuracy for the $z$-component as the projected step while retaining the computational cost of the standard IRK methods. The proposed method, therefore, provides a computationally efficient alternative that significantly improves the accuracy of the $z$-component without increasing the computational cost. This is accomplished by modifying the last internal stage $\overline{\Lambda_s} = \Lambda_s + \Pi_s$ in the numerical solution $\tilde{z}_1$, which ensures that the hidden constraint $g_y(y)f(y,z) = 0$ agrees with the numerical solution $(y,\tilde{z}_1)$. We have then established the existence and uniqueness of the solution to the reverse of the IPIRK-DAE3 methods with Radau I and Lobatto $IIIC^*$ coefficients and analyzed their local error. Finally, we have discussed the application of modified Newton type methods to solve the nonlinear system of equations of IPIRK-DAE3 methods. Several numerical examples illustrate the theoretical results established in this paper and suggest that the proposed methods retain the classical order of convergence of the underlying Runge-Kutta methods in both differential components.

\end{document}